\documentclass[11pt]{elsarticle}

\usepackage{amsmath,amssymb,amsthm,array}
\usepackage{lmodern}
\usepackage[a4paper,left=3cm,right=3cm,top=3.5cm,bottom=3.5cm]{geometry}
\usepackage[unicode]{hyperref}
\newtheorem{thm}{Theorem}[section]
\newtheorem{lem}[thm]{Lemma}
\newtheorem{pro}[thm]{Proposition}

\newtheorem{cor}[thm]{Corollary}

\numberwithin{equation}{section}

\hypersetup{pdftitle={On three conjectures of Lev on restricted sumsets},pdfauthor={Yujie Wang}}
\begin{document}
\begin{frontmatter}
\title{On three conjectures of Lev on restricted sumsets\tnoteref{mytitlenote}}
\tnotetext[mytitlenote]{This work was supported by the National Natural Science Foundation of China (Grant No. 12101007) and the Natural Science Foundation of Anhui Province (Grant No. 2008085QA06).}
\author[mymainaddress]{Yujie Wang\corref{mycorrespondingauthor}}
\ead{wangyujie9291@126.com}
\cortext[mycorrespondingauthor]{Corresponding author}
\address[mymainaddress]{School of Mathematics and Statistics, Anhui Normal University, Wuhu 241002, P. R. China}
\begin{abstract}
Let $A$ and $B$ be two finite nonempty subsets of an abelian group $G$. Write
$$A\mathbin{\widehat{+}}B=\{a+b:a\in A,\ b\in B,\ a\neq b\}.$$
In this paper we prove that
$$|A\mathbin{\widehat{+}}B|\geqslant|A|+|B|-2-\min_{z\in A+B}|A\cap(z-B)|,$$
as conjectured by Lev. In particular, if $A\mathbin{\widehat{+}}B\neq A+B$, then
$$|A|+|B|\leqslant|A\mathbin{\widehat{+}}B|+|\{x\in G:2x=0\}|+2.$$
For each $d\geqslant3$, we give a counterexample in $(\mathbb Z_4)^d$ to his conjecture that
$$|A\mathbin{\widehat{+}}B|\geqslant\min\{|A+B|,|A|+|B|-1\}-2.$$
The difference between the conjectured bound and $|A\mathbin{\widehat{+}}B|$ is $d-2$.
As an application, if $0\in A\subseteq\mathbb Z_m$, $|A|\geqslant2$ and $\gcd(a,m)=1$ for all $a\in A\setminus\{0\}$, we obtain
$$|A\mathbin{\widehat{+}}A|\geqslant\min\{m,2|A|-3\}.$$
\end{abstract}
\end{frontmatter}
\thispagestyle{plain}

\section{Introduction}
Let $A$ and $B$ be two finite nonempty subsets of an abelian group $G$. Write
$$A+B=\{a+b:a\in A,\ b\in B\},$$
$$A\mathbin{\widehat{+}}B=\{a+b:a\in A,\ b\in B,\ a\neq b\}$$
and put
$$\nu(z)=|A\cap(z-B)|,\qquad \mu(A,B)=\min_{z\in A+B}\nu(z).$$
By the theorem of Kemperman and Scherk (see \cite[Theorem 1.3]{Lev3}), we have
\begin{equation}\label{eq:ks}
|A+B|\geqslant |A|+|B|-\mu(A,B).
\end{equation}
Put $S=A\mathbin{\widehat{+}}B$, $D=(A+B)\setminus S$ and $G[2]=\{x\in G:2x=0\}$.
Since
$$\{y\in G:2y=2x\}=x+G[2]\qquad(x\in G),$$
the doubling constant $L(G)$ defined by Lev \cite{Lev1} is $|G[2]|$.
If $D\neq\emptyset$ and $|G[2]|<\infty$, then by \cite[Theorem 4]{Lev2},
$$|S|>\left(1-\frac{|A||B|}{(|A|+|B|)^2}\right)(|A|+|B|)-|G[2]|-2.$$
For lower bounds under more general restrictions on the pairs $(a,b)\in A\times B$, see also Huicochea \cite{Huicochea}.

For $S\neq\emptyset$, Pan and Sun \cite[Theorem 1.3]{PanSun} proved that
$$|S|\geqslant |A|+|B|-1-\min_{z\in S}\nu(z)$$
if $G$ is elementary abelian, and that
$$|S|\geqslant |A|+|B|-2-\min_{z\in S}\nu(z)$$
if the torsion subgroup of $G$ is cyclic.
For finite cyclic $G$, if some $z\in S$ has exactly one representation $z=a+b$ with $a\in A$, $b\in B$ and $a\neq b$, then by Petrov \cite[Theorem 5 in the arXiv version]{Petrov},
$$|S|\geqslant |A|+|B|-3.$$
For finite $G$, Guo \cite{Guo} proved that if $|A|+|B|=|G|+|G[2]|$, then $|S|\geqslant|G|-2$.

In this paper we prove the following conjecture of Lev \cite[Conjecture 4.1]{Lev3}.

\begin{thm}\label{thm:main}
Let $A$ and $B$ be two finite nonempty subsets of an abelian group $G$. Then
\begin{equation}\label{eq:lev}
|A\mathbin{\widehat{+}}B|\geqslant |A|+|B|-2-\mu(A,B).
\end{equation}
\end{thm}

In particular, let $A,B\subseteq\mathbb Z_m$ and $A\cap(-B)=\{0\}$. Then $\nu(0)=1$. By Theorem \ref{thm:main},
$$|A\mathbin{\widehat{+}}B|\geqslant |A|+|B|-3.$$
This answers the question raised by Lev \cite[p.~181]{Lev3}.

In 2000, Lev \cite[Conjecture 2]{Lev1} conjectured the following result. In 2005, he stated its contrapositive \cite[Conjecture 3.1]{Lev3} and observed that it follows from \eqref{eq:lev} (see \cite[Corollary 4.2 and Proposition 4.2]{Lev3}).

\begin{cor}\label{cor:lev}
Let $A$ and $B$ be two finite nonempty subsets of an abelian group $G$. If $A\mathbin{\widehat{+}}B\neq A+B$, then
$$|A|+|B|\leqslant |A\mathbin{\widehat{+}}B|+|G[2]|+2.$$
\end{cor}
\begin{proof}
Take $z\in D$ and $a\in A\cap B$ with $2a=z$. Then
$$A\cap(z-B)=\{x\in A\cap B:2x=z\}=(A\cap B)\cap(a+G[2]).$$
Thus $\mu(A,B)\leqslant\nu(z)\leqslant|G[2]|$. The result follows from Theorem \ref{thm:main}.
\end{proof}

If $D\neq\emptyset$ and $|G[2]|<\infty$, the difference between the lower bounds for $|S|$ in Theorem \ref{thm:main} and Corollary \ref{cor:lev} is $|G[2]|-\mu(A,B)$.
Both bounds are sharp. Let $k\geqslant2$ and let $m\geqslant2k-1$ be an odd integer. As in Lev's example \cite[p.~186]{Lev3}, put $H=(\mathbb Z_2)^r$ with $r\geqslant0$ and
$$G=\mathbb Z_m\oplus H,\qquad A=B=\{0,1,\ldots,k-1\}\times H.$$
Then $A+B=\{0,1,\ldots,2k-2\}\times H$. For $1\leqslant i\leqslant 2k-3$ and $x\in H$, put $j=\min\{i,k-1\}$. Since $0\leqslant i-j<j$, we have
$$(i,x)=(j,x)+(i-j,0)\in S.$$
For $j=0,k-1$ and $x\in H$, we have $(2j,x)\in S$ if and only if $x\neq0$. Thus
$$D=\{(0,0),(2k-2,0)\}.$$
For $0\leqslant i\leqslant2k-2$ and $x\in H$,
$$\nu((i,x))=|H|\min\{i+1,2k-1-i\}.$$
Hence $\mu(A,B)=|H|=|G[2]|$ and
$$|S|=(2k-1)|H|-2=|A|+|B|-2-\mu(A,B).$$
In particular, if $r=0$, then
$$\min_{z\in A+B}\nu(z)=1<2=\min_{z\in S}\nu(z).$$

Lev \cite[Conjecture 5.1]{Lev3} further conjectured that
\begin{equation}\label{eq:levfive}
|S|\geqslant\min\{|A+B|,|A|+|B|-1\}-2.
\end{equation}
By \eqref{eq:ks}, \eqref{eq:levfive} implies \eqref{eq:lev}. If $G[2]=\{0\}$, then by Corollary \ref{cor:lev}, either $S=A+B$ or $|S|\geqslant |A|+|B|-3$. Hence \eqref{eq:levfive} holds in this case. Thus, as observed by Lev \cite[p.~192]{Lev3}, his Conjectures~3.1, 4.1 and 5.1 are equivalent if $G[2]=\{0\}$.

We give the following counterexamples to \eqref{eq:levfive}.

\begin{thm}\label{thm:counter}
Let $d\geqslant3$ be an integer and let $G=(\mathbb Z_4)^d$. There exist nonempty sets $B\subseteq A\subseteq G$ such that
$$|A|+|B|=|G|,\qquad A+B=G,\qquad \mu(A,B)=2^{d-1}$$
and
$$|A\mathbin{\widehat{+}}B|=|G|-d-1.$$
\end{thm}

For $A,B$ in Theorem \ref{thm:counter},
$$\min\{|A+B|,|A|+|B|-1\}-2-|A\mathbin{\widehat{+}}B|=d-2.$$
Thus \eqref{eq:levfive} is false and the difference is unbounded.

Write $2^{\wedge}A=A\mathbin{\widehat{+}}A$. In 1994, Dias da Silva and Hamidoune \cite{DH} proved the Erd\H{o}s--Heilbronn conjecture that for a prime $p$ and $A\subseteq\mathbb Z_p$ with $|A|\geqslant2$,
$$|2^{\wedge}A|\geqslant \min\{p,2|A|-3\}.$$
For a finite abelian group $G$ of order greater than one, let $p(G)$ be the least prime divisor of $|G|$. K\'arolyi \cite{Karolyi1} proved that
$$|2^{\wedge}A|\geqslant \min\{p(G),2|A|-3\}\qquad(A\subseteq G,\ |A|\geqslant2).$$
For $G=\mathbb Z_m$, under Chowla's condition on $A$, we have the following corollary.

\begin{cor}\label{cor:chowla}
Let $m\geqslant2$ and let $A\subseteq\mathbb Z_m$ be a set of $k\geqslant2$ elements. If there exists $a_0\in A$ such that
$$\gcd(a-a_0,m)=1\qquad(a\in A\setminus\{a_0\}),$$
then
$$|2^{\wedge}A|\geqslant \min\{m,2k-3\}.$$
\end{cor}

For odd $m$, Corollary \ref{cor:chowla} follows from Corollary \ref{cor:lev} and Chowla's theorem \cite{Chowla}. For even $m$, it suffices that $a-a_0$ is odd for all $a\in A\setminus\{a_0\}$. 

For a subgroup $H$ of $G$, $X\in G/H$ and $F\subseteq G$, write $F_X=F\cap X$. For $U\subseteq G$, put
$$2\cdot U=\{2x:x\in U\},\qquad \operatorname{Stab}(U)=\{x\in G:U+x=U\}.$$

By \cite[Proposition 4.1]{Lev3}, it suffices to prove \eqref{eq:lev} for $\mu(A,B)=1$. In fact, let $z\in A+B$ with $\nu(z)=\mu(A,B)=t$. Write
$$B\cap(z-A)=\{b_1,\ldots,b_t\},\qquad B'=B\setminus\{b_2,\ldots,b_t\}.$$
Since $|B'\cap(z-A)|=1$, if \eqref{eq:lev} holds for $A,B'$, then
$$|S|\geqslant |A\mathbin{\widehat{+}}B'|\geqslant |A|+|B'|-3=|A|+|B|-2-t.$$

We first prove \eqref{eq:lev} for finite cyclic groups and for groups of odd order. In the proof of Theorem \ref{thm:main}, we then take a finite group of least order in which \eqref{eq:lev} fails. By Propositions \ref{pro:repeated} and \ref{pro:transversal}, for the pair in \eqref{eq:minpair} with $|B|$ minimal,
$$\nu(z)=1\quad(z\in D),\qquad |G[2]|=2.$$
We complete the proof by considering the two cosets of $2\cdot G$.

\section{Restricted products of roots of unity}\label{sec:roots}

\begin{pro}\label{pro:cyclic}
If $G$ is finite cyclic, then \eqref{eq:lev} holds.
\end{pro}

Let $G$ be the multiplicative group of the $m$th roots of unity. For $A,B\subseteq G$, put
$$AB=\{xy:x\in A,\ y\in B\},\qquad C=\{xy:x\in A,\ y\in B,\ x\neq y\},\qquad D=AB\setminus C.$$
Let $|A|=a$, $|B|=b$ and suppose that some element of $AB$ has a unique representation as $xy$, $x\in A$, $y\in B$.
Suppose, for a contradiction, that
\begin{equation}\label{eq:small}
|C|\leqslant a+b-4.
\end{equation}
By \eqref{eq:ks}, $|AB|\geqslant a+b-1$. Hence
$$3\leqslant |D|\leqslant |A\cap B|\leqslant\min\{a,b\}.$$

For $X\subseteq G$, put $p_X(t)=\prod_{x\in X}(t-x)$. Write
$$u_x=\frac{x^{a-2}}{p'_A(x)},\qquad v_y=\frac1{p'_B(y)},\qquad
U_i=\sum_{x\in A}u_xx^i,\qquad V_i=\sum_{y\in B}v_yy^i\qquad(i\in\mathbb Z).$$
Comparing the coefficients of $t^{|X|-1}$ in
$$t^j=\sum_{x\in X}\frac{x^j p_X(t)}{(t-x)p'_X(x)}\qquad(0\leqslant j\leqslant |X|-1),$$
we have
\begin{equation}\label{eq:zero}
U_{2-a}=\cdots=U_0=0,\qquad V_0=\cdots=V_{b-2}=0.
\end{equation}
For $j\geqslant1$, put
$$F_j(i)=U_iV_{i+j}-U_{i+1}V_{i+j-1},\qquad H_i=F_2(i-1).$$
Then
\begin{equation}\label{eq:char}
F_j(i)=\sum_{c\in C}c^i\sum_{\substack{x\in A,\ y\in B\\xy=c}}u_xv_y(y-x)y^{j-1}.
\end{equation}
Put $d=a+b-4$. By \eqref{eq:zero},
$$F_j(i)=0\qquad(2-a\leqslant i\leqslant b-2-j,\quad 1\leqslant j\leqslant d).$$
In fact, $U_i=U_{i+1}=0$ if $i<0$ and $V_{i+j-1}=V_{i+j}=0$ if $i\geqslant0$ in this range.
Since $F_1$ has $d$ consecutive zeros, by \eqref{eq:small}, \eqref{eq:char} and the Vandermonde determinant,
\begin{equation}\label{eq:W}
U_iV_{i+1}=U_{i+1}V_i\qquad(i\in\mathbb Z).
\end{equation}
If $x_0y_0$ has a unique representation in $AB$, then
$$u_{x_0}v_{y_0}(y_0-x_0)=0.$$
Thus $x_0=y_0$. Replacing $A,B$ by $x_0^{-1}A,x_0^{-1}B$ and defining $U_i,V_i$ for these sets, we may assume that $1=1\cdot1$ has a unique representation. Thus $1\in D$ and
\begin{equation}\label{eq:unique}
\sum_{i=0}^{m-1}U_iV_{i+j}
=\sum_{x\in A,\ y\in B}u_xv_yy^j\sum_{i=0}^{m-1}(xy)^i
=m u_1v_1\neq0\qquad(j\in\mathbb Z).
\end{equation}

By \eqref{eq:zero} and \eqref{eq:unique}, there exists $i$ such that $U_iV_i\neq0$ and $U_{i-1}V_{i-1}=0$. By \eqref{eq:W}, $U_{i-1}=V_{i-1}=0$. Hence $H_i=-U_iV_i\neq0$.
Since $H_{3-a}=\cdots=H_{b-3}=0$, by \eqref{eq:small}, \eqref{eq:char} and the Vandermonde determinant, $|C|=d$ and
$$H_i=\sum_{c\in C}h_c c^i,\qquad h_c\neq0\quad(c\in C).$$

Let $2\leqslant j\leqslant d+1$. Among the sequences $\big(\sum_{c\in C}w_c c^i\big)_{i\in\mathbb Z}$, those vanishing for $2-a\leqslant i\leqslant b-2-j$ form a space of dimension $d-(d+1-j)=j-1$. This space contains $(F_j(i))_{i\in\mathbb Z}$ and $(H_{i+t})_{i\in\mathbb Z}$ for $1\leqslant t\leqslant j-1$. Since $h_c\neq0$ for $c\in C$, the latter $j-1$ sequences are linearly independent. For $j>d+1$, the first $d$ of them span the space of all sequences $\big(\sum_{c\in C}w_c c^i\big)_{i\in\mathbb Z}$. Thus, for each $j\geqslant2$, there exist $\lambda_{j,1},\ldots,\lambda_{j,j-1}\in\mathbb C$ such that
\begin{equation}\label{eq:F}
F_j(i)=\sum_{t=1}^{j-1}\lambda_{j,t}H_{i+t}\qquad(i\in\mathbb Z).
\end{equation}
Write
\begin{equation}\label{eq:F3}
F_3(i)=\beta H_{i+1}+\gamma H_{i+2}
\end{equation}
and
\begin{equation}\label{eq:F4}
F_4(i)=\alpha H_{i+1}+\delta H_{i+2}+\varepsilon H_{i+3}.
\end{equation}
By \eqref{eq:W},
$$\begin{aligned}
V_i F_3(i-2)&=V_{i+1}H_{i-1}+V_{i-1}H_i,\\
U_i F_3(i-1)&=U_{i+1}H_i+U_{i-1}H_{i+1}.
\end{aligned}$$
If $U_iV_i\neq0$, then by \eqref{eq:W},
$$\frac{U_{i-1}}{U_i}=\frac{V_{i-1}}{V_i},\qquad
\frac{U_{i+1}}{U_i}=\frac{V_{i+1}}{V_i}.$$
Thus by \eqref{eq:F3}, for $X=U,V$,
\begin{equation}\label{eq:ident}
\begin{aligned}
(X_{i+1}-\beta X_i)H_{i-1}&=(\gamma X_i-X_{i-1})H_i,\\
(X_{i+1}-\beta X_i)H_i&=(\gamma X_i-X_{i-1})H_{i+1}.
\end{aligned}
\end{equation}

If $\beta=\gamma=0$, then for $U_iV_i\neq0$, $U_{i-1}V_{i-1}=0$, we have $U_{i-1}=V_{i-1}=0$ and $H_i=-U_iV_i\neq0$. By \eqref{eq:ident}, $U_{i+1}=V_{i+1}=0$.
Since $U,V$ are periodic and $U_0V_0=0$, by \eqref{eq:W}, we have $U_iV_{i+1}=0$ for every $i$, contrary to \eqref{eq:unique}.

Put $U'_i=V_{-i}$, $V'_i=U_{-i}$. Then
\begin{equation}\label{eq:reverse}
F'_j(i)=F_j(-i-j),\qquad H'_i=H_{-i},\qquad
\lambda'_{j,t}=\lambda_{j,j-t}\quad(1\leqslant t\leqslant j-1),
\end{equation}
where the coefficients for $F'_j$ are chosen as in \eqref{eq:F}. In particular, $\beta'=\gamma$ and $\gamma'=\beta$.
The sets of roots for $U',V'$ are $B^{-1},A^{-1}$, respectively. The coefficients in these two sums are $u'_{y^{-1}}=v_y$ and $v'_{x^{-1}}=u_x$ for $y\in B$ and $x\in A$. In fact,
$$\begin{aligned}
\frac{y^{2-b}}{p'_{B^{-1}}(y^{-1})}&=(-1)^{b-1}\Big(\prod_{z\in B}z\Big)v_y,\\
\frac{1}{p'_{A^{-1}}(x^{-1})}&=(-1)^{a-1}\Big(\prod_{z\in A}z\Big)u_x.
\end{aligned}$$
The product $1$ still has a unique representation and $D$ is replaced by $D^{-1}$. Thus we may assume that $\gamma\neq0$.

\section{Recurrence relations}
We use the notation of Section \ref{sec:roots}.
In the following proofs, an interval of integers is denoted by $[r,s]$.
\begin{lem}\label{lem:generic}
Let $\beta\gamma\neq0$. There exists $k\neq0$ such that for every $i$ with $U_iV_i\neq0$,
$$H_{i-1}H_iH_{i+1}\neq0,\qquad H_i=kH_{i-1},\qquad H_{i+1}=kH_i.$$
\end{lem}
\begin{proof}
Let $[s,e]$ be a maximal interval of integers $i$ for which $U_iV_i\neq0$. By \eqref{eq:W},
$$U_{s-1}=V_{s-1}=U_{e+1}=V_{e+1}=0,\qquad
V_i=\frac{V_s}{U_s}U_i\quad(s-1\leqslant i\leqslant e+1).$$
Since $H_s=-U_sV_s\neq0$, by \eqref{eq:ident},
$$(U_{s+1}-\beta U_s)H_{s-1}=\gamma U_sH_s\neq0.$$
Suppose that $H_{i+1}=0$ for some $i\in[s,e]$ and take the least such $i$.
Since $H_i\neq0$, by \eqref{eq:ident},
$$U_{i+1}=\beta U_i,\qquad U_{i-1}=\gamma U_i,\qquad
H_i=(\beta\gamma-1)U_iV_i.$$
Hence $i<e$ and $\beta\gamma\neq1$.
If $i<j\leqslant e$, $U_j=\beta U_{j-1}$ and $H_j=0$, then
$$V_{j+1}=\frac{U_jV_j}{U_{j-1}}=\beta V_j,\qquad
U_{j+1}=\beta U_j.$$
By \eqref{eq:ident},
$$(\beta\gamma-1)U_{j-1}H_{j+1}
=(\gamma U_j-U_{j-1})H_{j+1}=0.$$
Thus $H_{j+1}=0$. It follows that $U_{e+1}=\beta U_e\neq0$, a contradiction.
Hence $H_i\neq0$ for $s-1\leqslant i\leqslant e+1$.

Put $t_i=H_i/H_{i-1}$ for $s\leqslant i\leqslant e+1$ and $c(t)=\beta+\gamma t$.
By \eqref{eq:ident}, for $s\leqslant i\leqslant e$ and $t\in\{t_i,t_{i+1}\}$,
\begin{equation}\label{eq:genrec}
U_{i+1}=c(t)U_i-tU_{i-1},\qquad V_{i+1}=c(t)V_i-tV_{i-1}.
\end{equation}
If $t_i\neq t_{i+1}$, then
\begin{equation}\label{eq:genchange}
U_{i-1}=\gamma U_i,\qquad U_{i+1}=\beta U_i,\qquad
H_i=(\beta\gamma-1)U_iV_i\neq0.
\end{equation}
Thus $t_s=t_{s+1}$ and $t_e=t_{e+1}$.
If $t_i\neq t_{i+1}$ and $t_{i+1}\neq t_{i+2}$, then
$U_i=\gamma U_{i+1}=\beta\gamma U_i$, contrary to \eqref{eq:genchange}.
Since $H_{s-1}=U_{s-2}V_s$ and $H_{e+1}=U_eV_{e+2}$,
\begin{equation}\label{eq:genedge}
U_{s-2}=-U_s/t_s,\qquad V_{e+2}=-t_{e+1}V_e.
\end{equation}
By \eqref{eq:genrec} and \eqref{eq:genedge}, for $s\leqslant i\leqslant e$,
\begin{equation}\label{eq:genouter}
U_{i-2}=\frac{c(t_i)U_{i-1}-U_i}{t_i},\qquad
V_{i+2}=c(t_{i+1})V_{i+1}-t_{i+1}V_i.
\end{equation}

Let $t_i=t_{i+1}=t$. By \eqref{eq:genrec} and \eqref{eq:genouter},
$$\begin{aligned}
tF_4(i-2)
&=(c(t)^2-t)U_{i-1}V_{i+1}+tU_iV_i\\
&\quad-c(t)(tU_{i-1}V_i+U_iV_{i+1})\\
&=(c(t)^2-t)H_i.
\end{aligned}$$
Thus by \eqref{eq:F4},
\begin{equation}\label{eq:genquad}
\alpha+\delta t+\varepsilon t^2=c(t)^2-t.
\end{equation}
Since $t_s=t_{s+1}$, $t_e=t_{e+1}$ and $t_i\neq t_{i+1}$ implies $t_{i+1}=t_{i+2}$, \eqref{eq:genquad} holds for $t=t_j$ with $s\leqslant j\leqslant e+1$.

Since $U_iV_i$ is periodic and vanishes for at least two consecutive integers $i$, we may take $[s,e]$ with $U_{s-2}V_{s-2}=0$.
Put $k=t_s$. By \eqref{eq:genedge} and \eqref{eq:W},
$$V_{s-2}=V_{s-3}=0,\qquad H_{s-2}=H_{s-3}=0.$$
By \eqref{eq:F3} and \eqref{eq:F4},
$$\begin{aligned}
U_{s-3}V_s&=\gamma H_{s-1}=\gamma U_{s-2}V_s,\\
U_{s-3}V_{s+1}-U_{s-2}V_s&=(\delta+\varepsilon k)H_{s-1}.
\end{aligned}$$
Since $V_{s+1}=c(k)V_s$, by \eqref{eq:genquad},
\begin{equation}\label{eq:genfirst}
\delta+\varepsilon k=\gamma c(k)-1,\qquad
\alpha=c(k)^2-k-k(\gamma c(k)-1)=\beta c(k).
\end{equation}
Hence $t_s=k$ for every such interval, since $\beta\gamma\neq0$.

By \eqref{eq:reverse},
$$t'_i=1/t_{1-i},\qquad
(\alpha',\delta',\varepsilon')=(\varepsilon,\delta,\alpha).$$
By \eqref{eq:genfirst} for $U'_i,V'_i$, there is an $h\neq0$ such that $t_{e+1}=h$
for every $[s,e]$ with $U_{e+2}V_{e+2}=0$, and
$$\varepsilon=\gamma c(h)/h.$$
By \eqref{eq:genfirst},
\begin{equation}\label{eq:gencoeff}
\alpha=\beta^2+\beta\gamma k,\quad
\delta=\beta\gamma-1-\beta\gamma k/h,\quad
\varepsilon=\gamma^2+\beta\gamma/h.
\end{equation}
Thus \eqref{eq:genquad} gives
$$\frac{\beta\gamma}{h}(t-k)(t-h)=0.$$

Suppose that $k\neq h$. Take consecutive maximal intervals
$[s_1,e_1],\ldots,[s_l,e_l]$ such that
$$U_{s_1-2}V_{s_1-2}=U_{e_l+2}V_{e_l+2}=0,\qquad
s_{j+1}=e_j+2\quad(1\leqslant j<l).$$
Since $t_{s_1}=k$, $t_{e_l+1}=h$ and $t_j\in\{k,h\}$ for $s_1\leqslant j\leqslant e_l+1$, take the least $i\in[s_1,e_l]$ with $t_i=k$ and $t_{i+1}=h$.
If $i=e_j+1$ for some $j<l$, then $U_i=V_i=0$. By \eqref{eq:genrec},
$$U_{i-2}=c(k)U_{i-1}/k,\qquad V_{i+2}=c(h)V_{i+1}.$$
Since $H_i=U_{i-1}V_{i+1}$, by \eqref{eq:F4} and \eqref{eq:gencoeff},
$$\begin{aligned}
0&=\alpha/k+\delta+\varepsilon h-c(k)c(h)/k+1\\
&=\beta\gamma(k-h)(1/k-1/h),
\end{aligned}$$
a contradiction.
Hence $s_j<i<e_j$ for some $j$. By \eqref{eq:genchange}, \eqref{eq:genouter} and \eqref{eq:F4},
$$\begin{aligned}
\alpha/k+\delta+\varepsilon h
&=\frac{F_4(i-2)}{H_i}\\
&=\frac{(\gamma c(k)-1)(\beta c(h)-h)-k\beta\gamma}
{k(\beta\gamma-1)}\\
&=\beta\gamma+\beta^2/k+\gamma^2h+(\beta\gamma-1)h/k.
\end{aligned}$$
By \eqref{eq:gencoeff},
$$(1-h/k)(\beta\gamma-1-\beta\gamma k/h)=0.$$
Hence
\begin{equation}\label{eq:gendelta}
\delta=0,\qquad \beta\gamma k/h=\beta\gamma-1.
\end{equation}
Since $t_{s_j}=k$ and $s_j<e_j$, by \eqref{eq:genrec},
$c(k)=U_{s_j+1}/U_{s_j}\neq0$. Thus $s_1<e_1$.

By \eqref{eq:F}, write
\begin{equation}\label{eq:genfive}
F_5(i)=p_1H_{i+1}+p_2H_{i+2}+p_3H_{i+3}+p_4H_{i+4}.
\end{equation}
Let $s=s_1$. Since $H_{s-3}=H_{s-2}=V_{s-1}=0$, by \eqref{eq:F4},
$$U_{s-4}V_s=\varepsilon H_{s-1},\qquad U_{s-4}=\varepsilon U_{s-2}.$$
By \eqref{eq:genrec} and \eqref{eq:genouter},
$$V_{s+1}=c(k)V_s,\qquad V_{s+2}=(c(k)^2-k)V_s.$$
Since $U_{s-3}=\gamma U_{s-2}$ and $H_{s+1}=kH_s=k^2H_{s-1}$, by \eqref{eq:genfive},
\begin{equation}\label{eq:genp}
\begin{aligned}
p_3+p_4k&=\frac{F_5(s-4)}{H_{s-1}}=\varepsilon c(k)-\gamma,\\
p_2+p_3k+p_4k^2&=\frac{F_5(s-3)}{H_{s-1}}
=\gamma(c(k)^2-k)-c(k).
\end{aligned}
\end{equation}
Thus by \eqref{eq:genfirst} and \eqref{eq:gendelta},
$$p_2=c(k)(\gamma c(k)-1-k\varepsilon)=c(k)\delta=0.$$
By \eqref{eq:reverse}, $k'=1/h$, $h'=1/k$, $\beta'+\gamma' k'=c(h)/h$ and $p'_j=p_{5-j}$ for $1\leqslant j\leqslant4$.
Since $k'\neq h'$, the preceding argument gives $\beta'+\gamma'k'\neq0$.
Applying \eqref{eq:genp} to $U'_i,V'_i$, we obtain
$$p_3=0,\qquad p_2+p_1/h=\alpha c(h)/h-\beta.$$
Thus
\begin{equation}\label{eq:genpone}
p_1=\beta(c(k)c(h)-h).
\end{equation}

If $t_{s+2}\neq k$, then by \eqref{eq:genchange},
$U_s=\gamma U_{s+1}=\gamma c(k)U_s$.
If $t_{s+2}=k$, then $H_{s+2}=k^3H_{s-1}$ and by \eqref{eq:genouter},
$$V_{s+3}=c(k)V_{s+2}-kV_{s+1}=(c(k)^3-2kc(k))V_s.$$
By \eqref{eq:genfive} and \eqref{eq:genp},
$$\begin{aligned}
p_1&=\frac{U_{s-2}V_{s+3}}{H_{s-1}}-p_4k^3\\
&=c(k)^3-2kc(k)-k\big(\gamma(c(k)^2-k)-c(k)\big)\\
&=\beta(c(k)^2-k).
\end{aligned}$$
By \eqref{eq:genpone}, $(k-h)(\gamma c(k)-1)=0$. Hence in either case $\gamma c(k)=1$.
Since $k'\neq h'$, applying this equality to $U'_i,V'_i$ gives
$$1=\gamma'(\beta'+\gamma' k')=\beta c(h)/h.$$
Thus by \eqref{eq:gendelta},
$$(1-\beta\gamma)^2=\gamma^2 k\cdot\beta^2/h
=\beta\gamma(\beta\gamma-1).$$
It follows that $\beta\gamma=1$, contrary to \eqref{eq:gendelta}.
Hence $k=h$ and for every $i$ with $U_iV_i\neq0$,
$$H_i=kH_{i-1}\neq0,\qquad H_{i+1}=kH_i.$$
\end{proof}

\begin{lem}\label{lem:singular}
Let $\beta=0$ and $\gamma\neq0$. Then the conclusion of Lemma \ref{lem:generic} holds.
\end{lem}
\begin{proof}
Let $[p,q]$ be a maximal interval of integers $i$ for which $U_iV_i\neq0$ and put $e=q-p+1$. Replace $i$ by $i+p-1$ in $U_i,V_i,H_i$ and $F_j(i)$. The coefficients in \eqref{eq:F} are unchanged. By \eqref{eq:W},
$$U_0=V_0=U_{e+1}=V_{e+1}=0,\qquad
U_iV_1=U_1V_i\quad(1\leqslant i\leqslant e).$$
Since $H_1=-U_1V_1\neq0$, by \eqref{eq:ident},
$$V_2H_0=\gamma V_1H_1\neq0.$$
Thus $e\geqslant2$. Put $t=H_1/H_0$. For $1\leqslant i<e$, by \eqref{eq:ident},
$$U_{i+1}H_i=(\gamma U_i-U_{i-1})H_{i+1},\qquad
U_{i+1}H_{i-1}=(\gamma U_i-U_{i-1})H_i.$$
As $U_{i+1}\neq0$, we have $H_i^2=H_{i-1}H_{i+1}$. Hence
\begin{equation}\label{eq:si-ratio}
H_i=t^iH_0\qquad(0\leqslant i\leqslant e).
\end{equation}
Since $H_e=-U_eV_e\neq0$, by \eqref{eq:ident} at $i=e$, we have $U_{e-1}=\gamma U_e$. Thus
\begin{equation}\label{eq:si-rec}
U_{i+1}=\gamma tU_i-tU_{i-1},\qquad
V_{i+1}=\gamma tV_i-tV_{i-1}\qquad(1\leqslant i\leqslant e).
\end{equation}
By \eqref{eq:F3},
$$U_{-2}V_1=F_3(-2)=\gamma H_0=\gamma U_{-1}V_1.$$
Thus $U_{-2}=\gamma U_{-1}$. By \eqref{eq:si-rec},
$$\begin{aligned}
F_4(-2)&=U_{-2}V_2-U_{-1}V_1=(\gamma^2t-1)H_0,\\
F_4(-1)&=U_{-1}V_3=t(\gamma^2t-1)H_0.
\end{aligned}$$
By \eqref{eq:F4} and \eqref{eq:si-ratio},
$$0=F_4(-1)-tF_4(-2)=\alpha(H_0-tH_{-1}).$$
Since $U_iV_i=0$ for at least two consecutive integers $i$, we may choose an interval with $U_{-1}V_{-1}=0$. Then $H_{-1}=0$. Hence $\alpha=0$. For every interval, by \eqref{eq:F4} at $i=-2$,
\begin{equation}\label{eq:si-delta}
\delta+1=(\gamma^2-\varepsilon)t.
\end{equation}
By \eqref{eq:si-rec},
$$U_{e-2}=(\gamma^2-t^{-1})U_e.$$
Since $U_eV_{e+3}=F_3(e)=\gamma H_{e+2}$, we have
$$\begin{aligned}
F_4(e-2)&=U_{e-2}V_{e+2}=(\gamma^2-t^{-1})H_{e+1},\\
F_4(e-1)&=U_{e-1}V_{e+3}-U_eV_{e+2}=\gamma^2H_{e+2}-H_{e+1}.
\end{aligned}$$
By \eqref{eq:F4} and \eqref{eq:si-delta},
\begin{equation}\label{eq:si-end}
\delta(H_{e+1}-tH_e)=0,\qquad
(\gamma^2-\varepsilon)(H_{e+2}-tH_{e+1})=0.
\end{equation}

Suppose that $\varepsilon=\gamma^2$. Then $\delta=-1$ and $H_{e+1}=tH_e$ by \eqref{eq:si-delta} and \eqref{eq:si-end}. Thus
$$U_eV_{e+2}=H_{e+1}=-tU_eV_e,\qquad V_{e+2}=-tV_e.$$
Hence the second equality in \eqref{eq:si-rec} holds also for $i=e+1$.
By \eqref{eq:F}, there exist $c_1,c_2,c_3,c_4$ such that
\begin{equation}\label{eq:si-five}
\begin{aligned}
\sum_{j=1}^4c_jH_{i+j}
&=F_5(i)-\gamma F_4(i+1)+F_3(i+1)\\
&=(U_i-\gamma U_{i+1})V_{i+5}
-U_{i+2}(V_{i+3}-\gamma V_{i+4}).
\end{aligned}
\end{equation}
Since $U_{-2}=\gamma U_{-1}$ and $U_0=0$, the right-hand side of \eqref{eq:si-five} is zero for $i=-2$. As $U_1=-tU_{-1}$ and $V_4=t(\gamma V_3-V_2)$, it is zero for $i=-1$ as well. Thus
$$c_1H_{-1}+(c_2+c_3t+c_4t^2)H_0=0,\qquad
c_1+t(c_2+c_3t+c_4t^2)=0.$$
Taking an interval with $H_{-1}=0$, we have $c_1=0$. Thus $c_2+c_3t+c_4t^2=0$ for every interval.
By \eqref{eq:F4},
$$U_{-3}V_1=F_4(-3)=-H_{-1}+\gamma^2H_0.$$
Since $V_2=\gamma tV_1$, by \eqref{eq:si-five} at $i=-3$,
$$\begin{aligned}
c_2H_{-1}+(c_3+c_4t)H_0
&=(U_{-3}-\gamma U_{-2})V_2+\gamma U_{-1}V_1\\
&=-\gamma tH_{-1}+\gamma H_0.
\end{aligned}$$
Hence
$$\left(\gamma t+c_2\right)(H_0-tH_{-1})=0.$$
If $H_{-1}=0$, then $t=-c_2/\gamma$. Otherwise $U_{-1}V_{-1}=-H_{-1}\neq0$, and either $t=-c_2/\gamma$ or $t=H_0/H_{-1}$. In the latter case, $t$ equals the ratio for the interval ending at $-1$. By periodicity and the existence of two consecutive zeros of $U_iV_i$, we have $t=-c_2/\gamma$ for every interval. This proves the lemma in this case.

Let $\varepsilon\neq\gamma^2$. By \eqref{eq:si-delta}, $t=(\delta+1)/(\gamma^2-\varepsilon)$ for every interval. If $\delta\neq0$, the result follows from \eqref{eq:si-end}.
Let $\delta=0$. Then
$$H_{e+2}=tH_{e+1},\qquad H_{e+2}=-U_{e+2}V_{e+2}.$$
Thus, if $H_{e+1}\neq0$, then $U_{e+2}V_{e+2}\neq0$.

We now use the original indices. Suppose that $H_i\neq0$ and $U_iV_i=U_{i+1}V_{i+1}=0$. Then $U_{i-1}V_{i-1}=0$ by the preceding conclusion. Since $U_{i-1}V_{i+1}=H_i\neq0$, by \eqref{eq:W},
$$V_{i-1}=U_{i+1}=U_i=V_i=0.$$
It follows from \eqref{eq:F3} that
$$U_{i-1}V_{i+2}=F_3(i-1)=\gamma H_{i+1}=0.$$
Hence $V_{i+2}=0$. Since $\alpha=\delta=0$, by \eqref{eq:F4},
$$-H_i=F_4(i-2)=\varepsilon H_{i+1}=0,$$
a contradiction. Thus
\begin{equation}\label{eq:si-support}
\{i:H_i\neq0\}=\bigcup_{[p,q]}[p-1,q],
\end{equation}
where the union is over all the maximal intervals $[p,q]$ with $U_iV_i\neq0$ for $p\leqslant i\leqslant q$.

Put $Q_i=U_iV_i$ and $R_i=U_iV_{i+1}$. By \eqref{eq:W},
$$R_i=U_{i+1}V_i,\qquad Q_i=0\ \Longrightarrow\ R_{i-1}=R_i=0.$$
Thus by \eqref{eq:si-rec},
$$R_i+tR_{i-1}=\gamma tQ_i\qquad(i\in\mathbb Z).$$
By \eqref{eq:unique},
$$\sum_{i=0}^{m-1}R_i=\sum_{i=0}^{m-1}Q_i=mu_1v_1\neq0.$$
Hence $\gamma t=1+t$. For $[p,q]$ as in \eqref{eq:si-support}, by \eqref{eq:si-rec},
$$U_{p+j}-U_{p+j-1}=t^jU_p,\qquad
V_{p+j}-V_{p+j-1}=t^jV_p\qquad(0\leqslant j\leqslant q-p+1).$$
Since $U_{p-1}=U_{q+1}=0$ and $U_i\neq0$ for $p\leqslant i\leqslant q$, we have $t\neq1$ and $q-p+2$ is the order of $t$. Write $l=q-p+2$. For $0\leqslant j<l$,
$$\begin{aligned}
H_{p-1+j}&=t^jH_{p-1},\\
Q_{p-1+j}&=-tH_{p-1}\frac{(1-t^j)^2}{(1-t)^2},\\
R_{p-1+j}&=-tH_{p-1}\frac{(1-t^j)(1-t^{j+1})}{(1-t)^2}.
\end{aligned}$$

Since $|D|\geqslant3$, take $z\in D\setminus\{1,t^2\}$. Put
$$P=\{p:0\leqslant p<m,\ Q_{p-1}=0,\ Q_p\neq0\}.$$
The intervals in \eqref{eq:si-support} are pairwise disjoint. Since $z\notin C$, by \eqref{eq:char},
$$0=\sum_{i=0}^{m-1}H_iz^{-i}
=\sum_{p\in P}H_{p-1}z^{1-p}\sum_{j=0}^{l-1}(t/z)^j.$$
Since $t^l=1$, for $s=0,2$ we have
$$\begin{aligned}
(1-t^s/z)\sum_{p\in P}H_{p-1}z^{1-p}\sum_{j=0}^{l-1}(t^s/z)^j
&=(1-z^{-l})\sum_{p\in P}H_{p-1}z^{1-p}\\
&=(1-t/z)\sum_{i=0}^{m-1}H_i z^{-i}=0.
\end{aligned}$$
Hence
$$\sum_{p\in P}H_{p-1}z^{1-p}\sum_{j=0}^{l-1}(t^s/z)^j=0\qquad(s=0,1,2).$$
It follows that
$$\begin{aligned}
0&=\frac1m\sum_{i=0}^{m-1}Q_iz^{-i}
=\sum_{\substack{x\in A\cap B\\x^2=z}}u_xv_x,\\
0&=\frac1m\sum_{i=0}^{m-1}R_iz^{-i}
=\sum_{\substack{x\in A\cap B\\x^2=z}}xu_xv_x.
\end{aligned}$$
Since $z\in D$, there are one or two such $x$. Hence $u_xv_x=0$ for each such $x$, a contradiction.
\end{proof}

\section{Proof of Proposition \ref{pro:cyclic}}
Let $U_i,V_i,H_i$ be as in Section \ref{sec:roots}. By Lemmas \ref{lem:generic} and \ref{lem:singular}, there exists $k\neq0$ such that if $U_iV_i\neq0$, then
\begin{equation}\label{eq:hrat}
H_i=kH_{i-1}\neq0,\qquad H_{i+1}=kH_i.
\end{equation}
By \eqref{eq:ident}, for $X=U,V$,
$$X_{i+1}+kX_{i-1}=(\beta+\gamma k)X_i\qquad(U_iV_i\neq0).$$
By \eqref{eq:W}, if $U_iV_i=0$, then $U_iV_{i-1}=U_iV_{i+1}=0$. Thus
$$U_iV_{i+1}+kU_iV_{i-1}=(\beta+\gamma k)U_iV_i\qquad(i\in\mathbb Z).$$
Summing over $0\leqslant i<m$, by \eqref{eq:unique}, we have
\begin{equation}\label{eq:coef}
\beta+\gamma k=1+k.
\end{equation}

Let $[p,q]$ be a maximal interval of integers $i$ for which $U_iV_i\neq0$.
By \eqref{eq:W}, $U_{p-1}=V_{p-1}=U_{q+1}=V_{q+1}=0$.
For $X=U,V$, by \eqref{eq:coef}, we have
$$X_{i+1}-X_i=k(X_i-X_{i-1})\qquad(p\leqslant i\leqslant q).$$
Hence
\begin{equation}\label{eq:run}
X_{p-1+j}=X_p\sum_{t=0}^{j-1}k^t\qquad(1\leqslant j\leqslant q-p+2).
\end{equation}
Since $X_{q+1}=0$ and $X_i\neq0$ for $p\leqslant i\leqslant q$, we have $k\neq1$ and $q-p+2$ is the order of $k$. Denote this order by $l$.
If $l=2$, then $p=q$ for every such interval. By \eqref{eq:W}, $U_iV_{i+1}=0$ for all $i$, contrary to \eqref{eq:unique}. Thus $l\geqslant3$.

If $H_i\neq0$ and $U_iV_i=0$, then $U_{i-1}V_{i+1}=H_i\neq0$. By \eqref{eq:W},
\begin{equation}\label{eq:gap}
U_i=V_i=0,\qquad H_{i-1}=-U_{i-1}V_{i-1},\qquad H_{i+1}=-U_{i+1}V_{i+1}.
\end{equation}
Let $[s,s+M]$ be a maximal interval of integers $i$ for which $H_i\neq0$. By \eqref{eq:hrat} and \eqref{eq:gap},
$$U_s=V_s=U_{s+M}=V_{s+M}=0,\qquad H_{s+j}=k^j H_s\quad(0\leqslant j\leqslant M).$$
If $M>0$, then by \eqref{eq:gap}, $U_{s+1}V_{s+1}\neq0$. By \eqref{eq:run}, the first interval with $U_iV_i\neq0$ is $[s+1,s+l-1]$ and $s+l\leqslant s+M$. If $l<M$, we have $U_{s+l+1}V_{s+l+1}\neq0$ by \eqref{eq:gap}. Thus $l\mid M$, and
$$\{i\in[s,s+M]:U_iV_i\neq0\}=\bigcup_{0\leqslant j<M/l}[s+jl+1,s+(j+1)l-1].$$

Since $H_s=U_{s-1}V_{s+1}\neq0$, put
$$X_i=\frac{U_{s+i}}{U_{s-1}},\qquad Y_i=\frac{V_{s+i}}{V_{s+1}},\qquad Z_i=\frac{H_{s+i}}{H_s}.$$
Then $X_{-1}=Y_1=1$, $X_0=Y_0=0$ and
\begin{equation}\label{eq:norm}
X_iY_{i+j}-X_{i+1}Y_{i+j-1}=\sum_{t=1}^{j-1}\lambda_{j,t}Z_{i+t}\qquad(j\geqslant2).
\end{equation}
Write $g_i=(1-k^i)/(1-k)$. We have
\begin{equation}\label{eq:block}
X_i=-kg_i,\qquad Y_i=g_i,\qquad Z_i=k^i\qquad(0\leqslant i\leqslant M).
\end{equation}
Indeed, if $M>0$, then $-X_1Y_1=Z_1=k$. Hence \eqref{eq:block} holds for $0\leqslant i\leqslant l$ by \eqref{eq:run}.
If it holds for $0\leqslant i\leqslant jl<M$, $j\geqslant1$, then
$$X_{jl-1}=-kg_{l-1}=1,\qquad X_{jl-1}Y_{jl+1}=Z_{jl}=1,\qquad
-X_{jl+1}Y_{jl+1}=Z_{jl+1}=k.$$
Thus $Y_{jl+1}=1$ and $X_{jl+1}=-k$. By \eqref{eq:run}, \eqref{eq:block} holds for $jl\leqslant i\leqslant(j+1)l$.
For $M=0$, \eqref{eq:block} holds as well.
Since $X_{M-1}=1$, $X_M=0$, $Z_M=1$ and $Z_{M+1}=0$, by \eqref{eq:norm} with $i=M-1$ and $j=2,3$, we have
\begin{equation}\label{eq:endpoint}
Y_{M+1}=1,\qquad Y_{M+2}=\beta.
\end{equation}

Let $r$ be the least length of a maximal interval of integers $i$ for which $H_i=0$.
For every $[s,s+M]$ as above, $Z_{-r}=\cdots=Z_{-1}=0$. Put $f_j=\lambda_{j+1,j}$ for $j\geqslant1$. By \eqref{eq:norm},
\begin{equation}\label{eq:before}
X_{-j}=X_{-j}Y_1-X_{1-j}Y_0=f_j\qquad(1\leqslant j\leqslant r+1).
\end{equation}
In particular, $f_1=1$. Take an interval $[s,s+M]$ with $Z_{-r-1}\neq0$. Since $Z_{-r}=0$, by \eqref{eq:hrat} and \eqref{eq:gap}, we have
$$X_{-r-1}=Y_{-r-1}=0,\qquad X_{-r-2}Y_{-r}=Z_{-r-1}\neq0,\qquad X_{-r}Y_{-r}=0.$$
Thus by \eqref{eq:before},
\begin{equation}\label{eq:double}
f_r=f_{r+1}=0.
\end{equation}

Suppose that $[s,s+M]$ and $[s',s'+M']$ are two such intervals with $M<M'$. Denote the sequences for the second interval by $X'_i,Y'_i,Z'_i$.
Since $l\mid M$, $l\mid M'$ and $l\geqslant3$, we have $M+2<M'$.
By \eqref{eq:block} and \eqref{eq:before},
$$X'_i=X_i,\qquad Z'_i=Z_i\qquad(-r\leqslant i\leqslant M).$$
By \eqref{eq:coef}, \eqref{eq:block} and \eqref{eq:endpoint},
$$Y'_{M+1}-Y_{M+1}=0,\qquad Y'_{M+2}-Y_{M+2}=\gamma k,\qquad Z'_{M+1}-Z_{M+1}=k.$$
Let $M-r\leqslant i\leqslant M-1$ and $j=M+2-i$. Subtracting \eqref{eq:norm} for $X,Y,Z$ from that for $X',Y',Z'$, we have
$$\gamma k X_i=\lambda_{j,j-1}k=kf_{M+1-i}.$$
Thus by \eqref{eq:block} and \eqref{eq:before}, for $2\leqslant j\leqslant r+1$,
$$f_j=\begin{cases}
-\gamma k g_{M+1-j},&j\leqslant M+1,\\
\gamma f_{j-M-1},&j>M+1.
\end{cases}$$
Since $\gamma\neq0$, $f_1=1$ and $g_i=0$ if and only if $l\mid i$, no two consecutive terms of $f_1,\ldots,f_{r+1}$ are zero, contrary to \eqref{eq:double}.

Thus $M$ is the same for all the maximal intervals $[s,s+M]$ with $H_i\neq0$ for $s\leqslant i\leqslant s+M$.
Put $I=\{s:0\leqslant s<m,\ H_{s-1}=0,\ H_s\neq0\}$. Since $1\notin C$ and $l\mid M$, by \eqref{eq:char} and \eqref{eq:block},
$$0=\sum_{i=0}^{m-1}H_i=\sum_{s\in I}H_s\sum_{j=0}^M k^j=\sum_{s\in I}H_s.$$
By \eqref{eq:hrat} and \eqref{eq:block},
$$\sum_{i=0}^{m-1}U_iV_i=-k\sum_{s\in I}H_s\sum_{j=0}^M g_j^2=0,$$
contrary to \eqref{eq:unique}. Hence \eqref{eq:small} is false. This completes the proof of Proposition \ref{pro:cyclic}.

\section{Restricted sums in quotient groups}
Let $G$ be a finite abelian group. If $|G|$ is odd, write $x/2$ for the element $y\in G$ with $2y=x$. Throughout this section take $\lambda\in\{1,-2,-1/2\}$ if $|G|$ is odd and $\lambda=1$ otherwise. For $X,Y\subseteq G$, write
$$X+_\lambda Y=\{x+y:x\in X,\ y\in Y,\ x\neq\lambda y\}.$$

\begin{lem}\label{lem:reorient}
If \eqref{eq:lev} holds in $G$ and $|2\cdot Y|=|Y|$, then
\begin{equation}\label{eq:prlinear}
X+_\lambda Y\neq X+Y\quad\Longrightarrow\quad
|X+_\lambda Y|\geqslant |X|+|Y|-3.
\end{equation}
\end{lem}
\begin{proof}
Put $Z=G\setminus(-(X+_\lambda Y))$. If $X+_\lambda Y\neq X+Y$, then $0\in X+Y+Z$.
For $x\in X$, $y\in Y$, $z\in Z$ with $x+y+z=0$, we have $x=y$, $y=z$ or $x=z$ according as $\lambda=1,-2$ or $-1/2$.
Denote the corresponding two sets by $F_1,F_2$ and the remaining set by $F_3$. Then
$$(F_1\mathbin{\widehat{+}}F_2)\cap(-F_3)=\emptyset,\qquad (F_1+F_2)\cap(-F_3)\neq\emptyset.$$
For $\lambda=1$, we have $F_2=Y$ and $|2\cdot Y|=|Y|$. For $\lambda\neq1$, $|G|$ is odd. Thus $\mu(F_1,F_2)=1$. By \eqref{eq:lev},
$$|G|-|F_3|\geqslant |F_1\mathbin{\widehat{+}}F_2|
\geqslant |F_1|+|F_2|-3.$$
Thus $|G|-|Z|\geqslant |X|+|Y|-3$.
\end{proof}

\begin{pro}\label{pro:proj}
Let $H_0$ be a nontrivial proper subgroup of $G$ and let $\pi_0:G\longrightarrow G/H_0$ be the natural homomorphism. Suppose that \eqref{eq:lev} holds in $M$ and $G/M$ for $H_0\subseteq M\subsetneq G$. Let $U,V\subseteq G$ with
$$|2\cdot V|=|V|,\qquad |2\cdot\pi_0(V)|=|\pi_0(V)|.$$
Put $L=U+_\lambda V$. If $L\neq U+V$ and $|L|\leqslant |U|+|V|-4$, then
$$L+H_0=G,\qquad |U+H_0|+|V+H_0|\geqslant |G|+2|H_0|.$$
\end{pro}
\begin{proof}
Suppose that the proposition is false. For fixed $G,H_0,\lambda$, take a counterexample $(U,V)$ with $|U|+|V|$ minimal.
Take any $v\in V$ such that $\lambda v\in U$ and $(1+\lambda)v\notin L$.
Replacing $U,V$ by $U-\lambda v,V-v$, respectively, we have
$$0\in U\cap V,\qquad 0\notin L.$$

By Lemma \ref{lem:reorient}, \eqref{eq:prlinear} holds in $M$ and $G/M$ for $H_0\subseteq M\subsetneq G$ whenever $|2\cdot Y|=|Y|$. For a subgroup $M$ with $H_0\subseteq M\subsetneq G$ and $X,Y\in G/M$, suppose that $U_X,V_Y$ are nonempty and $|U_X+_\lambda V_Y|<|V_Y|$.
Then $X=\lambda Y$ and $U_X+_\lambda V_Y\neq U_X+V_Y$.
Taking $y\in Y$, by \eqref{eq:prlinear} applied to $U_X-\lambda y,V_Y-y$ in $M$,
$$|V_Y|-1\geqslant |U_X+_\lambda V_Y|\geqslant |U_X|+|V_Y|-3.$$
Thus for $U_X,V_Y\neq\emptyset$,
\begin{equation}\label{eq:prdiag}
|U_X+_\lambda V_Y|<|V_Y|\quad\Longrightarrow\quad
X=\lambda Y,\quad |U_X|\leqslant2,\quad |U_X+_\lambda V_Y|=|V_Y|-1,
\end{equation}
where the last equality follows by fixing an element of $U_X$.

Let $H_0\subseteq H\subsetneq G$. Write $Q=G/H$, let $\pi:G\longrightarrow Q$ be the natural homomorphism and put $\overline F=\pi(F)$ for $F\subseteq G$.
Let $|2\cdot\overline V|=|\overline V|$. Take $Y\subseteq\overline V$ with $0\in Y$ such that
\begin{equation}\label{eq:prmax}
\delta=|\overline U|+|Y|-|\overline U+Y|
=\max_{0\in Y'\subseteq\overline V}(|\overline U|+|Y'|-|\overline U+Y'|).
\end{equation}
Taking $Y'=\{0\}$, we have $\delta\geqslant1$.

We first prove that
\begin{equation}\label{eq:prfull}
\delta\geqslant2\quad\Longrightarrow\quad Y=\overline V.
\end{equation}
Suppose that $\delta\geqslant2$ and $Y\neq\overline V$.
Put $P=\overline U+Y$ and $V'=V\cap\pi^{-1}(Y)$.
Then $0\in(U+V')\setminus(U+_\lambda V')$, $U+_\lambda V'\subseteq L$ and $V'+H_0\subseteq V+H_0$.
Since $|V'|<|V|$, by the minimality of $|U|+|V|$,
\begin{equation}\label{eq:prsub}
|L\cap\pi^{-1}(P)|\geqslant |U+_\lambda V'|\geqslant |U|+|V'|-3.
\end{equation}
For $J\subseteq\overline V\setminus Y$, put
$$R(J)=(\overline U+_\lambda J)\setminus P,\qquad
D(J)=(\overline U+J)\setminus(P\cup R(J)).$$
By \eqref{eq:prmax} applied to $Y\cup J$,
$$|R(J)|+|D(J)|=|(\overline U+J)\setminus P|\geqslant |J|.$$
If $|R(J)|<|J|$, then $D(J)\neq\emptyset$ and
$D(J)\cap(\overline U+_\lambda(Y\cup J))=\emptyset$.
By \eqref{eq:prlinear} in $Q$,
$$\begin{aligned}
|P|+|J|-1&\geqslant |P|+|R(J)|\geqslant|\overline U+_\lambda(Y\cup J)|\\
&\geqslant|\overline U|+|Y|+|J|-3=|P|+|J|+\delta-3.
\end{aligned}$$
Hence
\begin{equation}\label{eq:prdef}
|R(J)|<|J|\quad\Longrightarrow\quad \delta=2,\quad |R(J)|=|J|-1,\quad D(J)\neq\emptyset.
\end{equation}

For $1\leqslant i\leqslant|H|$, put
$$J_i=\{j\in\overline V\setminus Y:|V_j|\geqslant i\},\qquad
P_i=\{z\in Q\setminus P:|L_z|\geqslant i\}.$$
If $z=l+j\in R(J_i)$ with $l\in\overline U$, $j\in J_i$ and $l\neq\lambda j$, then $U_l+V_j\subseteq L_z$ and $|L_z|\geqslant i$. Thus $R(J_i)\subseteq P_i$.
Let $I=\{i:1\leqslant i\leqslant |H|,\ |P_i|<|J_i|\}$.
By \eqref{eq:prdef},
\begin{equation}\label{eq:prout}
|L\setminus\pi^{-1}(P)|=\sum_{i=1}^{|H|}|P_i|\geqslant
\sum_{i=1}^{|H|}|J_i|-|I|=|V|-|V'|-|I|.
\end{equation}
By \eqref{eq:prsub}, $I\neq\emptyset$. Hence $\delta=2$ and
\begin{equation}\label{eq:prloss}
P_i=R(J_i),\qquad |R(J_i)|=|J_i|-1\qquad(i\in I).
\end{equation}
Let $K=\operatorname{Stab}(P)$, $k=|K|$, $u=|\overline U+K|-|\overline U|$ and $w=|Y+K|-|Y|$.
By Kneser's theorem \cite{Kneser},
$$|P|=|\overline U+K|+|Y+K|-k,\qquad u+w=k-2.$$
Hence $k\geqslant2$. For $X\in Q/K$, write $u_X=|X\setminus\overline U|$.

Let $i\in I$. By \eqref{eq:prloss}, we may take $J\subseteq J_i$ of least cardinality such that
$$|R(J)|=|J|-1,\qquad D(J)\subseteq D(J_i).$$
By \eqref{eq:prdef}, take $j\in J$ with $\lambda j\in\overline U$ and $(1+\lambda)j\in D(J)$. Put
$$X=j+K,\quad Z=(1+\lambda)j+K,\quad
J'=\{l\in J:(\overline U+l)\cap Z\neq\emptyset\}.$$
Then $Z\cap P=\emptyset$ and $j\in J\cap X\subseteq J'$.
If $|R(J)\cap Z|\geqslant |J'|$, then by \eqref{eq:prdef},
$$\begin{aligned}
|J\setminus J'|-1&\leqslant |R(J\setminus J')|
\leqslant |R(J)\setminus Z|\\
&\leqslant |J|-1-|J'|=|J\setminus J'|-1.
\end{aligned}$$
Hence $R(J\setminus J')=R(J)\setminus Z$. Since $(\overline U+(J\setminus J'))\cap Z=\emptyset$, we have $D(J\setminus J')\subseteq D(J)\subseteq D(J_i)$, contrary to the choice of $J$. Thus
\begin{equation}\label{eq:prupper}
|R(J)\cap Z|\leqslant |J'|-1.
\end{equation}
Since $(1+\lambda)j\notin\overline U+_\lambda J$ and $j\mapsto(1+\lambda)j$ is injective on $\overline V$,
$$(1+\lambda)j-(J'\setminus X)
\subseteq(\overline U+K)\setminus(\overline U\cup\lambda X).$$
Hence $|J'\setminus X|\leqslant u-u_{\lambda X}$. By \eqref{eq:prlinear} in $Q$,
$$\begin{aligned}
|R(J)\cap Z|
&\geqslant|(\overline U\cap\lambda X)+_\lambda(J\cap X)|\\
&\geqslant k-u_{\lambda X}+|J\cap X|-3\\
&\geqslant k-u+|J'|-3=|J'|+w-1.
\end{aligned}$$
By \eqref{eq:prupper}, $w=0$ and equality holds throughout.
If $J\cap X=\{j\}$, then
$$|(\overline U\cap\lambda X)+_\lambda(J\cap X)|=k-u_{\lambda X}-1>k-u_{\lambda X}+1-3,$$
a contradiction.
Take $l\in(J\cap X)\setminus\{j\}$.
By \eqref{eq:prloss}, $(1+\lambda)j\in D(J_i)$ gives
$$i-1\geqslant |L_{(1+\lambda)j}|\geqslant |V_j|-1\geqslant i-1.$$
Thus for each $i\in I$, we have $j_i,l_i\in J_i$ such that
\begin{equation}\label{eq:prchoose}
\begin{gathered}
j_i\neq l_i,\quad j_i+K=l_i+K,\quad |V_{j_i}|=i,\\
\lambda j_i\in\overline U,\qquad (1+\lambda)j_i\in D(J_i).
\end{gathered}
\end{equation}

Put $\mathcal X=\{j_i+K:i\in I\}$. For $X\in\mathcal X$, put
$I_X=\{i\in I:j_i\in X\}$ and $m=\max I_X$.
For $i\in I_X$, we have $l_m\in J_m\subseteq J_i$.
If $i<m$, then $|V_{j_i}|=i<m\leqslant|V_{l_m}|$.
Hence $j_i\neq l_m$ for all $i\in I_X$. By \eqref{eq:prchoose},
$$\{(1+\lambda)j_i-l_m:i\in I_X\}\subseteq\lambda X\setminus\overline U.$$
Since the $j_i$ are distinct and $j\mapsto(1+\lambda)j$ is injective on $\overline V$, we have
\begin{equation}\label{eq:prholes}
u_{\lambda X}\geqslant |I_X|\geqslant1\quad(X\in\mathcal X),\qquad
\sum_{X\in\mathcal X}u_{\lambda X}\geqslant|I|.
\end{equation}

Put $M=\pi^{-1}(K)$. Since $P\neq Q$, we have $M\neq G$. Identify $G/M$ with $Q/K$ and let $\varphi:Q\longrightarrow Q/K$ be the natural homomorphism.
Put $A'=\varphi(\overline U)$ and $B'=\varphi(Y)$. Since $w=0$,
$$\varphi^{-1}(B')=Y,\qquad B'\cap\mathcal X=\emptyset.$$
For $0\in T\subseteq B'$, by \eqref{eq:prmax},
$$\begin{aligned}
2&\geqslant|\overline U|+|\varphi^{-1}(T)|-|\overline U+\varphi^{-1}(T)|\\
&=k(|A'|+|T|-|A'+T|)-u.
\end{aligned}$$
Since $u=k-2$, for $T'\subseteq B'\setminus\{0\}$, taking $T=T'\cup\{0\}$, we have
$$|(A'+T')\setminus A'|\geqslant |T'|.$$
By Hall's theorem, for $t\in B'\setminus\{0\}$, take $s_t\in A'$ such that the $s_t+t$ are distinct and do not belong to $A'$.
If $s_t=\lambda t$, then $s_t\neq\lambda X$ for every $X\in\mathcal X$. By \eqref{eq:prholes}, $u_{s_t}\leqslant u-1=k-3$ and
$|U_{s_t}|\geqslant k-u_{s_t}\geqslant3$.
Thus by \eqref{eq:prdiag},
$$|U_{s_t}+_\lambda V'_t|\geqslant |V'_t|\qquad(t\in B'\setminus\{0\}),$$
where $t$ is viewed as a coset of $M$ in $G$.

For $s\in A'\setminus\{0\}$, we have $U_s\subseteq U_s+V'_M$.
For $X\in\mathcal X$, we have $\lambda X\in A'\setminus\{0\}$.
Since $\pi(V'_M)=K$,
$$\pi(U_{\lambda X}+V'_M)=\lambda X,\qquad
|U_{\lambda X}+V'_M|\geqslant |U_{\lambda X}|+u_{\lambda X}.$$
Since $0\in(U_M+V'_M)\setminus(U_M+_\lambda V'_M)$, by \eqref{eq:prlinear} in $M$ and \eqref{eq:prholes},
$$\begin{aligned}
|U+_\lambda V'|
&\geqslant|U_M+_\lambda V'_M|+\sum_{s\in A'\setminus\{0\}}|U_s+V'_M|
 +\sum_{t\in B'\setminus\{0\}}|U_{s_t}+_\lambda V'_t|\\
&\geqslant |U_M|+|V'_M|-3+|U|-|U_M|+|I|+|V'|-|V'_M|\\
&=|U|+|V'|-3+|I|.
\end{aligned}$$
Since $U+_\lambda V'\subseteq L\cap\pi^{-1}(P)$, by \eqref{eq:prout}, $|L|\geqslant |U|+|V|-3$, a contradiction. This proves \eqref{eq:prfull}.

Suppose that $|\overline U+\overline V|\geqslant|\overline U|+|\overline V|-1$. By \eqref{eq:prfull}, $\delta=1$.
For $J\subseteq\overline V\setminus\{0\}$, by \eqref{eq:prmax} applied to $J\cup\{0\}$,
$$|(\overline U+J)\setminus\overline U|\geqslant |J|.$$
By Hall's theorem, there exist $l_j\in\overline U$ $(j\in\overline V\setminus\{0\})$ such that
\begin{equation}\label{eq:prmatch}
l_j+j\notin\overline U,\qquad
|\{l_j+j:j\in\overline V\setminus\{0\}\}|=|\overline V|-1.
\end{equation}

Suppose that $|V_H|\geqslant2$. Put
$$J=\{j\in\overline V\setminus\{0\}:|L_{l_j+j}|<|V_j|\}.$$
For $j\in J$, by \eqref{eq:prdiag}, $l_j=\lambda j$, $|U_{\lambda j}|\leqslant2$ and $|L_{l_j+j}|\geqslant|V_j|-1$.
Take $y\in V_H\setminus\{0\}$. Since $0,y\in V$ and $|2\cdot V|=|V|$, we have $2y\neq0$. Hence
$$|U_{\lambda j}+V_H|\geqslant|U_{\lambda j}\cup(U_{\lambda j}+y)|\geqslant |U_{\lambda j}|+1\qquad(j\in J).$$
By \eqref{eq:prlinear} in $H$ and \eqref{eq:prmatch},
$$\begin{aligned}
|L|&\geqslant|U_H+_\lambda V_H|+\sum_{l\in\overline U\setminus\{0\}}|U_l+V_H|
+\sum_{j\in\overline V\setminus\{0\}}|L_{l_j+j}|\\
&\geqslant|U_H|+|V_H|-3+|U|-|U_H|+|J|+|V|-|V_H|-|J|\\
&=|U|+|V|-3,
\end{aligned}$$
a contradiction. Thus $V_H=\{0\}$.
Since $v$ was arbitrary, we have $U+V_j\subseteq L$ for $j\in\overline V$ with $|V_j|\geqslant2$. Hence
\begin{equation}\label{eq:prlarge}
|L_{l+j}|\geqslant |V_j|\qquad(l\in\overline U,\ j\in\overline V,\ |V_j|\geqslant2).
\end{equation}
If $\overline L=\overline U+\overline V$, then by \eqref{eq:prmatch} and \eqref{eq:prlarge},
$$|L|\geqslant |U\setminus\{0\}|+\sum_{j\in\overline V\setminus\{0\}}|L_{l_j+j}|
\geqslant |U|+|V|-2,$$
a contradiction.
Take $l\in\overline U$, $j\in\overline V$ with $l+j\notin\overline L$. Then $l=\lambda j$, $U_l=\{\lambda y\}$ and $V_j=\{y\}$ for some $y\in V$.
Translating $U,V$ by $-\lambda y,-y$, respectively, and choosing the $l_j$ again, we have $U_H=V_H=\{0\}$, $0\notin\overline L$, and \eqref{eq:prmatch} and \eqref{eq:prlarge} hold.
By \eqref{eq:prlinear} in $Q$,
$$|\overline L|\geqslant |\overline U+_\lambda\overline V|\geqslant|\overline U|+|\overline V|-3.$$
By \eqref{eq:prmatch} and \eqref{eq:prlarge},
$$\begin{aligned}
|L|-|\overline L|
&\geqslant\sum_{l\in\overline U\setminus\{0\}}(|U_l|-1)
+\sum_{\substack{j\in\overline V\\ |V_j|\geqslant2}}(|V_j|-1)\\
&=|U|-|\overline U|+|V|-|\overline V|.
\end{aligned}$$
Thus $|L|\geqslant|U|+|V|-3$, a contradiction.

We have proved that for $H_0\subseteq H\subsetneq G$ with $|2\cdot\overline V|=|\overline V|$,
\begin{equation}\label{eq:prcrit}
|\overline U+\overline V|\leqslant|\overline U|+|\overline V|-2.
\end{equation}
Let $H=H_0$. Suppose that $\overline U+\overline V\neq Q$. Put $K=\operatorname{Stab}(\overline U+\overline V)$, $k=|K|$ and $M=\pi^{-1}(K)$. Then $H_0\subseteq M\neq G$. By \eqref{eq:prcrit} and Kneser's theorem,
$$|\overline V+K|-|\overline V|\leqslant k-2.$$
Suppose that distinct $X,Y\in Q/K$ meet $\overline V$ and $X+X=Y+Y$. If $k$ is even, take $t\in K$ of order $2$. Since $\overline V\cap(\overline V+t)=\emptyset$, we have $|X\cap\overline V|,|Y\cap\overline V|\leqslant k/2$. If $k$ is odd, take $s\in X-Y$. Since $2s\in K=2\cdot K$, take $t\in s+K$ with $2t=0$. Then $t\neq0$ and
$$((Y\cap\overline V)+t)\cap(X\cap\overline V)=\emptyset.$$
In either case $|X\setminus\overline V|+|Y\setminus\overline V|\geqslant k$, a contradiction. Thus doubling is injective on the image of $V$ in $G/M$.
For the images of $U,V$ in $G/M$, their sumset has trivial stabilizer.
By Kneser's theorem, this contradicts \eqref{eq:prcrit} with $H$ replaced by $M$.
Hence $|\overline U|+|\overline V|\geqslant |Q|+2$.
For each $z\in Q$, we have $|\overline U\cap(z-\overline V)|\geqslant2$. Since $j\mapsto(1+\lambda)j$ is injective on $\overline V$, we have $z\in\overline U+_\lambda\overline V\subseteq\overline L$.
Thus $L+H_0=G$ and $|U+H_0|+|V+H_0|\geqslant|G|+2|H_0|$, a contradiction.
\end{proof}

\section{Groups of odd order}
\begin{pro}\label{pro:odd}
If $G$ is finite of odd order, then \eqref{eq:lev} holds.
\end{pro}

Suppose that Proposition \ref{pro:odd} is false. Take a finite abelian group $G$ of least odd order for which \eqref{eq:lev} fails and let $A,B\subseteq G$ be two sets for which it fails. By Proposition \ref{pro:cyclic}, $G$ is not cyclic. Thus for some odd prime $p$, $G$ has a subgroup $E$ isomorphic to $\mathbb Z_p\oplus\mathbb Z_p$. By the minimality of $|G|$ and Lemma \ref{lem:reorient}, \eqref{eq:prlinear} holds in every nontrivial proper subgroup of $G$ and in the corresponding quotient.

Put $C=G\setminus(-S)$. By \eqref{eq:ks}, $D\neq\emptyset$. Thus $\mu(A,B)=1$ and
\begin{equation}\label{eq:oddtotal}
|A|+|B|+|C|\geqslant |G|+4.
\end{equation}
For $a\in A$, $b\in B$ and $c\in C$,
$$a+b+c=0\quad\Longrightarrow\quad a=b,\quad c=-2a.$$
Since $D\neq\emptyset$, we have $0\in A+B+C$.

Let $(U,V,W)$ be a permutation of $(A,B,C)$. Take $\lambda$ such that $u=\lambda v$ for every $u\in U$, $v\in V$ and $w\in W$ with $u+v+w=0$, and put $L=G\setminus(-W)$. Then
\begin{equation}\label{eq:oddbound}
U+_\lambda V\subseteq L,\qquad |L|\leqslant |U|+|V|-4.
\end{equation}
Here $\lambda$ is $1$ if $W=C$, $-2$ if $U=C$ and $-1/2$ if $V=C$.

Since $0\in U+V+W$, we have $U+_\lambda V\neq U+V$. By \eqref{eq:oddbound} and Proposition \ref{pro:proj}, for each nontrivial proper subgroup $M$ of $G$,
\begin{equation}\label{eq:triodense}
|U+M|+|V+M|\geqslant |G|+2|M|.
\end{equation}

Let $H$ be any subgroup of order $p$ of $E$. Put $Q=G/H$, $q=|Q|$ and let $\pi:G\longrightarrow Q$ be the natural homomorphism. Write $\overline F=\pi(F)$ for $F\subseteq G$. Put
$$r=|\overline U|,\quad s=|\overline V|,\quad t=|\overline W|,\qquad
u_i=|U_i|,\quad v_i=|V_i|,\quad w_i=|W_i|.$$
Take $(U,V,W)$ with $t\geqslant r\geqslant s$. Put
$$n=\max_{i\in Q}u_i,\qquad m=\max_{j\in Q}v_j,\qquad d=r+s-q-1.$$
By \eqref{eq:triodense}, $d\geqslant1$. Take $i\in\overline U$ and $j\in\overline V$. If $U_i+_\lambda V_j\neq U_i+V_j$, then $i=\lambda j$. Taking $y\in V_j$, by \eqref{eq:prlinear} applied to $U_i-\lambda y,V_j-y$ in $H$, we have $|U_i+_\lambda V_j|\geqslant u_i+v_j-3$. Thus by the Cauchy--Davenport theorem and \eqref{eq:oddbound},
\begin{equation}\label{eq:oddsize}
|L_{i+j}|\geqslant
\begin{cases}
\min\{p,u_i+v_j-1\},&i\neq\lambda j,\\
\min\{p,u_i+v_j-3\},&i=\lambda j.
\end{cases}
\end{equation}
In particular, if $i\neq\lambda j$ and $w_{-i-j}>0$, then
\begin{equation}\label{eq:oddthree}
u_i+v_j+w_{-i-j}\leqslant p+1.
\end{equation}
For each $i\in\overline U$, since $s+t\geqslant q+2$, there are at least two $j\in\overline V$ with $w_{-i-j}>0$. Hence $n\leqslant p-1$. Similarly, $m\leqslant p-1$.

\begin{lem}\label{lem:oddmax}
We have $n+m\leqslant p$ and $|L_l|\geqslant m$ for all $l\in Q$.
\end{lem}
\begin{proof}
Take $j_0\in\overline V$ with $v_{j_0}=m$ and $F\subseteq\overline V\setminus\{j_0\}$ with
$$|F|=d,\qquad b=\max_{j\in F}v_j\leqslant\min_{j\in\overline V\setminus F}v_j.$$
For $i\in\overline U$ and $l\in Q$,
$$\begin{aligned}
|\{j:v_j\geqslant b\}\cap(-i-\overline W)|&\geqslant s-d+1+t-q\geqslant2,\\
|\{j:v_j\geqslant b\}\cap(l-\overline U)|&\geqslant s-d+1+r-q=2.
\end{aligned}$$
Since $\lambda$ and $1+\lambda$ act bijectively on $Q$, by \eqref{eq:oddthree} and \eqref{eq:oddsize},
$$n+b\leqslant p,\qquad |L_l|\geqslant b\quad(l\in Q).$$
Suppose that $b<m$. For $b+2\leqslant h\leqslant m$, put
$$J_h=\{j\in Q:v_j\geqslant h\},\qquad R_h=\{i\in\overline U:u_i\leqslant p-h+1\}.$$
By \eqref{eq:oddsize},
\begin{equation}\label{eq:oddsum}
\begin{aligned}
\sum_{i\in\overline U}|L_{i+j_0}|
&\geqslant|U|+\sum_{i\in\overline U}\min\{p-u_i,m-1\}-2\\
&=|U|+rb+\sum_{h=b+2}^m|R_h|-2.
\end{aligned}
\end{equation}
If $i\in\overline U$ and $j\in J_h$, then taking $u\in U_i$, we have
$$u+(V_j\setminus\{\lambda^{-1}u\})\subseteq L_{i+j},\qquad |L_{i+j}|\geqslant h-1.$$
Since $j_0\in J_h$ and $|L_l|\geqslant b$ for all $l\in Q$,
\begin{equation}\label{eq:oddout}
\sum_{l\in Q\setminus(\overline U+j_0)}|L_l|
\geqslant(q-r)b+\sum_{h=b+2}^m(|\overline U+J_h|-r).
\end{equation}

Let $b+2\leqslant h\leqslant m$ and put $\delta=r+|J_h|-|\overline U+J_h|$.
Since $|\overline U\cap(-j_0-\overline W)|\geqslant r+t-q\geqslant2$, by \eqref{eq:oddthree}, we have $u_i\leqslant p-m$ for some $i\in\overline U$. Thus $|R_h|\geqslant1$.
Let $\delta\geqslant2$. Since $J_h\cap F=\emptyset$, we have
$$|\overline U+J_h|\leqslant r+|J_h|-2\leqslant r+s-d-2=q-1.$$
Put $K=\operatorname{Stab}(\overline U+J_h)$. By Kneser's theorem, $\{0\}\neq K\neq Q$ and
$$|\overline U+K|-r+|J_h+K|-|J_h|=|K|-\delta.$$
Take $X\in Q/K$ with $X\cap J_h\neq\emptyset$. By \eqref{eq:triodense} applied to $U,W$ with $M=\pi^{-1}(K)$,
$$|\overline U+K|+|\overline W+K|\geqslant q+2|K|.$$
Hence there are at least two $Y\in Q/K$ with $Y\cap\overline U\neq\emptyset$ and $(-X-Y)\cap\overline W\neq\emptyset$. Take such a $Y\neq\lambda X$ and $l\in(-X-Y)\cap\overline W$. Then
$$\begin{aligned}
|(Y\cap\overline U)\cap(-l-(X\cap J_h))|
&\geqslant |K|-|Y\setminus\overline U|-|X\setminus J_h|\\
&\geqslant |K|-(|\overline U+K|-r)-(|J_h+K|-|J_h|)=\delta.
\end{aligned}$$
For each $i$ in the intersection, put $j=-l-i$. Then $i\neq\lambda j$ and by \eqref{eq:oddthree},
$$u_i\leqslant p+1-v_j-w_l\leqslant p-h.$$
Thus $|R_h|\geqslant\delta$.

Since $|\{j:v_j\geqslant b+1\}|\leqslant s-d=q-r+1$, by \eqref{eq:oddsum} and \eqref{eq:oddout},
$$\begin{aligned}
|L|&\geqslant |U|+qb-2+\sum_{h=b+2}^m (|R_h|+|\overline U+J_h|-r)\\
&\geqslant |U|+qb-2+\sum_{h=b+2}^m|J_h|\\
&\geqslant|U|+|V|-3+(q-s)b-(q-r)\geqslant|U|+|V|-3,
\end{aligned}$$
contrary to \eqref{eq:oddbound}. Thus $b=m$.
\end{proof}

\begin{lem}\label{lem:oddtwo}
For each $l\in Q$, we have $|L_l|\geqslant n+m-2$.
\end{lem}
\begin{proof}
Put $I=\{i:u_i=n\}$ and $J=\{j:v_j=m\}$.
Write $f=rn-|U|$ and $g=sm-|V|$. Take $j_0\in J$. By Lemma \ref{lem:oddmax} and \eqref{eq:oddsize},
$$\begin{aligned}
|L|&\geqslant\sum_{i\in\overline U}|L_{i+j_0}|+(q-r)m\\
&\geqslant|U|+r(m-1)-2+(q-r)m.
\end{aligned}$$
By \eqref{eq:oddbound},
$$sm-g-4\geqslant r(m-1)-2+(q-r)m.$$
Hence
\begin{equation}\label{eq:oddholes}
g\leqslant d-1-(q-s)(m-1).
\end{equation}

If $n=1$, the result follows from Lemma \ref{lem:oddmax}. Let $n\geqslant2$. For $2\leqslant i\leqslant n$, put $I_i=\{l:u_l\geqslant i\}$. If $l\in I_i+_\lambda J$, then by \eqref{eq:oddsize}, $|L_l|\geqslant m+i-1$. Thus by Lemma \ref{lem:oddmax},
$$|L|\geqslant qm+\sum_{i=2}^n|I_i+_\lambda J|.$$
By \eqref{eq:oddbound},
\begin{equation}\label{eq:oddlayers}
\sum_{i=2}^n(|I_i+_\lambda J|-|I_i|)\leqslant r-(q-s)m-g-4.
\end{equation}
Let $|J|\geqslant3$. By \eqref{eq:prlinear} in $Q$, $|I_i+_\lambda J|\geqslant\min\{|I_i+J|,|I_i|+|J|-3\}\geqslant |I_i|$. Since $|J|\geqslant s-g$, by \eqref{eq:oddlayers},
$$|I_i+_\lambda J|\leqslant |I_i|+|J|-4-(q-r)-(m-1)(q-s).$$
Thus by \eqref{eq:prlinear} in $Q$,
\begin{equation}\label{eq:oddordinary}
I_i+_\lambda J=I_i+J,\quad
|I_i+J|\leqslant |I_i|+|J|-4-(q-r)-(m-1)(q-s).
\end{equation}

We first consider $m=1$. Then $J=\overline V$ and $|J|=|V|\geqslant3$ by \eqref{eq:oddbound}, since $|L|\geqslant|U|-1$. If $I_i+J\neq Q$, put $K_i=\operatorname{Stab}(I_i+J)$. By \eqref{eq:oddordinary} and Kneser's theorem, $\{0\}\neq K_i\neq Q$. Since $|J+K_i|\geqslant 2|K_i|$ by \eqref{eq:triodense} with $M=\pi^{-1}(K_i)$,
$$|I_i+J|-|I_i|\geqslant |J+K_i|-|K_i|\geqslant |J+K_i|/2\geqslant s/2.$$
By \eqref{eq:oddlayers}, there is at most one such $i$. Since $I_{i+1}\subseteq I_i$, for $2\leqslant i<n$, $I_i+_\lambda J=Q$. Thus $|L_l|\geqslant n-1$ for each $l\in Q$.

Let $m\geqslant2$. If $s<q$, then by \eqref{eq:oddholes},
$$|J|\geqslant s-g\geqslant q-r+2+(q-s)(m-1)\geqslant3.$$
Since $I=I_n$ and $|I+J|\geqslant |J|$, by \eqref{eq:oddordinary}, $|I|\geqslant q-s+4$. Hence for each $l\in Q$ there are $i\in I$ and $j\in\overline V$ with $i+j=l$ and $i\neq\lambda j$. Thus $|L_l|\geqslant n$ for all $l\in Q$ if $s<q$.
Taking $i_0\in I$, whether $s<q$ or $s=q$, by \eqref{eq:oddsize},
$$|L|\geqslant\sum_{j\in\overline V}|L_{i_0+j}|+(q-s)n
\geqslant |V|+s(n-1)-2+(q-s)n.$$
By \eqref{eq:oddbound}, $f\leqslant d-1-(q-r)(n-1)$. Hence $f+g\leqslant2d-2$ by \eqref{eq:oddholes}.
For $l\in Q$, put $T_l=\{i\in\overline U:l-i\in\overline V,\ i\neq\lambda(l-i)\}$. Then
$$|T_l|\geqslant d,\qquad
\sum_{i\in T_l}(n-u_i+m-v_{l-i})\leqslant f+g<2|T_l|.$$
Thus $u_i+v_{l-i}\geqslant n+m-1$ for some $i\in T_l$. By \eqref{eq:oddsize}, $|L_l|\geqslant n+m-2$.
\end{proof}

Let $\mathcal H$ be the set of all the subgroups of order $p$ of $E$. For $F=A,B,C$, write
$$m_H(F)=\max_{i\in G/H}|F_i|\quad(H\in\mathcal H),\qquad
m_E(F)=\max_{X\in G/E}|F_X|.$$
By \eqref{eq:triodense} and \eqref{eq:oddthree} applied to each permutation of $(A,B,C)$, we have $m_H(F)\leqslant p-1$. Since $w_i=p-|L_{-i}|$, by Lemma \ref{lem:oddtwo},
\begin{equation}\label{eq:oddlines}
m_H(A)+m_H(B)+m_H(C)\leqslant p+2\qquad(H\in\mathcal H).
\end{equation}
For $F=A,B,C$, take $X\in G/E$ with $|F_X|=m_E(F)$. For $x\in F_X$, the sets $(x+H)\setminus\{x\}$ $(H\in\mathcal H)$ partition $X\setminus\{x\}$. Hence
\begin{equation}\label{eq:oddrays}
m_E(F)=1+\sum_{H\in\mathcal H}(|F\cap(x+H)|-1)
\leqslant\sum_{H\in\mathcal H}m_H(F)-p.
\end{equation}
Since $|F|\leqslant|G/E|m_E(F)$, by \eqref{eq:oddtotal} and \eqref{eq:oddlines},
\begin{equation}\label{eq:oddplanes}
\begin{aligned}
p^2+1&\leqslant m_E(A)+m_E(B)+m_E(C)\\
&\leqslant\sum_{H\in\mathcal H}(m_H(A)+m_H(B)+m_H(C))-3p\\
&\leqslant (p+1)(p+2)-3p=p^2+2.
\end{aligned}
\end{equation}
Thus equality holds in \eqref{eq:oddrays} for at least two of $A,B,C$.

Let equality hold in \eqref{eq:oddrays} for $F$ and let $|F_X|=m_E(F)$. Then
\begin{equation}\label{eq:oddequal}
|F\cap(x+H)|=m_H(F)\qquad(x\in F_X,\ H\in\mathcal H).
\end{equation}
Suppose that $F_X$ is not contained in a coset of any $H\in\mathcal H$. Take any $H\in\mathcal H$ with $k=m_H(F)\geqslant2$. Identify $E$ with $\mathbb F_p^2$ such that $H=\{0\}\times\mathbb F_p$. For $x\in X$, put $P=F_X-x$ and
$$P_i=\{y:(i,y)\in P\},\qquad I=\{i\in\mathbb F_p:P_i\neq\emptyset\}.$$
Then $|I|\geqslant2$ and $|P_i|=k$ for all $i\in I$. For $t\in\mathbb F_p$, put $H_t=\langle(1,t)\rangle$. For $i\in I$ and $y\in P_i$, by \eqref{eq:oddequal},
$$\sum_{j\in I\setminus\{i\}}\sum_{v\in P_j}\frac{v-y}{j-i}
=\sum_{t\in\mathbb F_p}t(m_{H_t}(F)-1).$$
Taking distinct $y,y'\in P_i$ and subtracting the two equalities, we have
$$k(y'-y)\sum_{j\in I\setminus\{i\}}\frac1{j-i}=0.$$
Let $f(T)=\prod_{j\in I}(T-j)$. Since $2\leqslant k\leqslant p-1$,
$$f''(i)=2f'(i)\sum_{j\in I\setminus\{i\}}\frac1{i-j}=0\qquad(i\in I).$$
Since $\deg f=|I|$, we have $f''=0$. Since $2\leqslant |I|\leqslant p$ and the coefficient of $T^{|I|-2}$ in $f''$ is $|I|(|I|-1)$, we have $|I|=p$. Hence $m_E(F)=pk$.

Since $m_E(F)>p$, we have $m_{H'}(F)\geqslant2$ for every $H'\in\mathcal H$. Thus $m_E(F)=p m_{H'}(F)$ for each $H'\in\mathcal H$. By \eqref{eq:oddrays},
$$pk=(p+1)k-p,$$
contrary to $k\leqslant p-1$. Hence $F_X$ is contained in a coset of some $H\in\mathcal H$.

Let $F_1,F_2$ be two of $A,B,C$ for which equality holds in \eqref{eq:oddrays}, and let $F_3$ be the remaining set. Then
$$m_E(F_i)=\max_{H\in\mathcal H}m_H(F_i)\leqslant p-1\qquad(i=1,2).$$
For every $H\in\mathcal H$, by \eqref{eq:oddplanes},
$$p m_H(F_3)\geqslant m_E(F_3)\geqslant p^2+1-2(p-1)>p(p-2).$$
Thus $m_H(F_3)=p-1$. By \eqref{eq:oddlines}, $m_H(F_1)+m_H(F_2)\leqslant3$. Since $F_1,F_2\neq\emptyset$, we have
$$m_H(F_1)\leqslant2,\qquad m_H(F_2)\leqslant2\qquad(H\in\mathcal H).$$
Hence $m_E(F_1),m_E(F_2)\leqslant2$. By \eqref{eq:oddplanes} and \eqref{eq:oddrays},
$$p^2-3\leqslant m_E(F_3)\leqslant (p+1)(p-1)-p=p^2-p-1,$$
a contradiction. This completes the proof of Proposition \ref{pro:odd}.

\section{Subgroups of order two}
Suppose that \eqref{eq:lev} fails for some $A$ and $B$.
Write $\langle A\cup B\rangle=H\oplus\mathbb Z^r$, where $H$ is finite.
Put $E=A\cup B\cup(A+B)$. Take a positive integer $m$ greater than the absolute values of all the coordinates of the projections of $E-E$ onto $\mathbb Z^r$. Then the natural homomorphism
$$H\oplus\mathbb Z^r\longrightarrow H\oplus(\mathbb Z_m)^r$$
is injective on $E$. Denoting this homomorphism by $\varphi$, we have
$$\begin{aligned}
|\varphi(A)|&=|A|,\qquad |\varphi(B)|=|B|,\\
|\varphi(A)\mathbin{\widehat{+}}\varphi(B)|&=|S|,\qquad
\mu(\varphi(A),\varphi(B))=\mu(A,B).
\end{aligned}$$
Thus \eqref{eq:lev} fails for the images of $A$ and $B$.

Throughout the rest of the proof take a finite abelian group $G$ of least order in which \eqref{eq:lev} fails. Thus \eqref{eq:lev} holds in every proper subgroup and every quotient by a nontrivial subgroup of $G$. By Propositions \ref{pro:cyclic} and \ref{pro:odd}, $G$ is noncyclic and $|G|$ is even. Take $A,B\subseteq G$ with
\begin{equation}\label{eq:minpair}
\mu(A,B)=1,\qquad |S|\leqslant |A|+|B|-4.
\end{equation}
Among such pairs, take one with $|B|$ minimal. By \eqref{eq:ks} and \eqref{eq:minpair}, $|D|\geqslant3$.
If $\nu(2x)=1$ for some $x\in A\cap B$, put $U=A\cup B$ and $V=A\cap B$. Then
$$|U|+|V|=|A|+|B|,\quad U\mathbin{\widehat{+}}V\subseteq S,\quad
U\cap(2x-V)=\{x\}.$$
By the minimality of $|B|$, we have $|B|\leqslant|V|$. Hence
\begin{equation}\label{eq:nested}
x\in A\cap B,\quad \nu(2x)=1\quad\Longrightarrow\quad B\subseteq A.
\end{equation}

Take $a\in A$, $b\in B$ with $\nu(a+b)=1$. For a nontrivial proper subgroup $H$ of $G$, let $\pi:G\longrightarrow G/H$ be the natural homomorphism. Write
$$U=\pi(A),\quad V=\pi(B),\quad R=\pi(a),\quad T=\pi(b).$$

\begin{lem}\label{lem:outer}
If $R=T$, $|U+V|\geqslant|U|+|V|-1$ and $B_J=J$ for each $J\in V\setminus\{R\}$, then
$$A_I-A_I\subseteq H[2]\quad\text{for some }I\in (U\cap V)\setminus\{R\}.$$
\end{lem}
\begin{proof}
Suppose that $A_I-A_I\not\subseteq H[2]$ for all such $I$. Put $P=(U+V)\setminus(U+R)$. Then $|P|\geqslant|V|-1$. Let $I\in U$, $J\in V$ and $I+J\in P$. Then $J\neq R$ and $B_J=J$. If $w\in(I+J)\setminus S$, then
$$w-x\in B_J,\qquad w-x=x\qquad(x\in A_I).$$
Hence $I=J$ and $A_I-A_I\subseteq H[2]$, a contradiction. Thus $\pi^{-1}(P)\subseteq S$. Since $\mu(A_R,B_R)=1$, by \eqref{eq:lev} applied to $A_R-a,B_R-a$ in $H$,
$$\begin{aligned}
|S|&\geqslant |H||P|+\sum_{I\in U\setminus\{R\}}|A_I+b|+|A_R\mathbin{\widehat{+}}B_R|\\
&\geqslant|B|-|B_R|+|A|-|A_R|+|A_R|+|B_R|-3,
\end{aligned}$$
contrary to \eqref{eq:minpair}.
\end{proof}

For $|H|=2$, put
$$U_0=\{X\in U:A_X=X\},\qquad V_0=\{Y\in V:B_Y=Y\},$$
$$F=\{Z\in G/H:Z\subseteq S\},\qquad E=(U+V)\setminus\pi(S).$$

\begin{lem}\label{lem:involution}
If $|H|=2$, then
$$|\pi(S)|\leqslant |U|+|V|-2-\min\{|E|,2\},\qquad \mu(U,V)\geqslant2.$$
\end{lem}
\begin{proof}
We have
\begin{equation}\label{eq:invcount}
|A|=|U|+|U_0|,\qquad |B|=|V|+|V_0|,\qquad |S|=|\pi(S)|+|F|.
\end{equation}
If $X\in U$, $Y\in V$ and $X\neq Y$, then $A_X+B_Y\subseteq S$. Hence
\begin{equation}\label{eq:invfull}
(U_0\mathbin{\widehat{+}}V)\cup(U\mathbin{\widehat{+}}V_0)\subseteq F.
\end{equation}
Since $\nu(a+b)=1$, we have $R+T\notin U_0+V_0$. Thus $R+T$ has a unique representation in $(U_0\cup\{R\})+(V_0\cup\{T\})$. If $R\in U_0$ or $T\in V_0$, then by \eqref{eq:invfull} and \eqref{eq:lev} in $G/H$,
$$|F|\geqslant |(U_0\cup\{R\})\mathbin{\widehat{+}}(V_0\cup\{T\})|
\geqslant |U_0|+|V_0|-2.$$
If $R\notin U_0$ and $T\notin V_0$, then
$$|F|+1\geqslant |(U_0\cup\{R\})\mathbin{\widehat{+}}(V_0\cup\{T\})|
\geqslant |U_0|+|V_0|-1.$$

Let $E\neq\emptyset$ and put $l=\min\{|E|,2\}$. For $X\in U$, $Y\in V$, we have
\begin{equation}\label{eq:invsingle}
X+Y\in E\quad\Longrightarrow\quad X=Y,\quad A_X=B_Y,\quad |A_X|=1.
\end{equation}
Take distinct $Z_1,\ldots,Z_l\in E$ and $X_i\in U\cap V$ with $X_i+X_i=Z_i$ for $1\leqslant i\leqslant l$. Put $L=\{X_1,\ldots,X_l\}$. By \eqref{eq:invsingle}, $L\cap(U_0\cup V_0)=\emptyset$ and $Z_1$ has a unique representation in $(U_0\cup L)+(V_0\cup L)$. By \eqref{eq:invfull} and \eqref{eq:lev} in $G/H$,
$$|F|+l-1\geqslant |(U_0\cup L)\mathbin{\widehat{+}}(V_0\cup L)|
\geqslant |U_0|+|V_0|+2l-3.$$
Thus, whether $E=\emptyset$ or not, by \eqref{eq:minpair} and \eqref{eq:invcount},
$$|\pi(S)|\leqslant |U|+|V|-2-\min\{|E|,2\}.$$
Since $U\mathbin{\widehat{+}}V\subseteq\pi(S)$, by \eqref{eq:ks} and \eqref{eq:lev} in $G/H$,
\begin{equation}\label{eq:invmu}
|\pi(S)|\geqslant|U|+|V|-\mu(U,V)-\min\{|E|,2\}.
\end{equation}
Hence $\mu(U,V)\geqslant2$.
\end{proof}

\begin{pro}\label{pro:isolated}
Let $a\in A$, $b\in B$ and $\nu(a+b)=1$. Then
$$A\cap(a+G[2])=\{a\},\qquad B\cap(b+G[2])=\{b\},\qquad
a+b+G[2]\subseteq A+B.$$
Moreover, for each subgroup $H$ of order $2$,
$$U_0\neq\emptyset\ \Longrightarrow\ \mu(U_0,V)\geqslant2,\qquad
V_0\neq\emptyset\ \Longrightarrow\ \mu(U,V_0)\geqslant2.$$
\end{pro}
\begin{proof}
For $t\in G[2]\setminus\{0\}$, put $H=\{0,t\}$ and let $\pi:G\longrightarrow Q=G/H$ be the natural homomorphism. Write $z=a+b$, $R=\pi(a)$ and $T=\pi(b)$. By Lemma \ref{lem:involution},
$$1+\nu(z+t)\geqslant |U\cap(\pi(z)-V)|\geqslant2.$$
Thus $z+G[2]\subseteq A+B$.

We first prove that
\begin{equation}\label{eq:invgoal}
T\notin V_0,\quad U_0\neq\emptyset\quad\Longrightarrow\quad \mu(U_0,V)\geqslant2.
\end{equation}
Suppose that $T\notin V_0$, $U_0\neq\emptyset$ and $\mu(U_0,V)=1$. Put $n=|V\setminus V_0|$, $e=|E|$ and $r=\mu(U,V)$. Since $\nu(z)=1$, we have $U\cap(\pi(z)-V_0)=\emptyset$. Hence
\begin{equation}\label{eq:invn}
2\leqslant r\leqslant |U\cap(\pi(z)-V)|\leqslant n.
\end{equation}
By \eqref{eq:invfull} and \eqref{eq:lev} in $Q$,
$$|F|\geqslant |U_0\mathbin{\widehat{+}}V|\geqslant|U_0|+|V|-3.$$
By \eqref{eq:minpair}, \eqref{eq:invcount} and \eqref{eq:invmu},
\begin{equation}\label{eq:invineq}
n+1\leqslant|U|+|V|-|\pi(S)|\leqslant r+\min\{e,2\}.
\end{equation}
By \eqref{eq:invsingle},
$$er\leqslant\sum_{Z\in E}|V\cap(Z-U)|\leqslant n.$$
If $e\geqslant2$, then $2r\leqslant n\leqslant r+1$, contrary to \eqref{eq:invn}. Thus by \eqref{eq:invn} and \eqref{eq:invineq},
$$e=1,\qquad r=n,\qquad |U+V|=|U|+|V|-n.$$
Write $E=\{Z\}$. We have
\begin{equation}\label{eq:invboth}
V\cap(Z-U)=V\setminus V_0=V\cap(\pi(z)-U).
\end{equation}
Since $T\notin V_0$, by \eqref{eq:invsingle}, $Z=T+T$ and $A_T=B_T=\{b\}$.
Let $s\in G[2]\setminus\{0\}$ with $a+s\in A$. Taking $H=\{0,s\}$, we have $R\in U_0$. Since $\nu(z)=1$, we have $T\notin V_0$ and $U_0\cap(\pi(z)-V)=\{R\}$. Thus $\mu(U_0,V)=1$. By the preceding argument,
\begin{equation}\label{eq:invb}
s\in G[2]\setminus\{0\},\quad a+s\in A
\quad\Longrightarrow\quad b\in A,\quad b+s\notin A.
\end{equation}

Take again $H=\{0,t\}$ with $T\notin V_0$, $U_0\neq\emptyset$ and $\mu(U_0,V)=1$.
Put $K=\operatorname{Stab}(U+V)$, $k=|K|$, $M=\pi^{-1}(K)$ and let $\varphi:Q\longrightarrow Q/K$ be the natural homomorphism. Put $U'=\varphi(U)$, $V'=\varphi(V)$, $X=\varphi(R)$ and $Y=\varphi(T)$. By Kneser's theorem,
\begin{equation}\label{eq:invk}
|U'+V'|=|U'|+|V'|-1,\qquad
|U+K|-|U|+|V+K|-|V|=k-n.
\end{equation}
For $I\in U'$, $J\in V'$ and $w\in I+J$, by \eqref{eq:invk},
$$|(U\cap I)\cap(w-(V\cap J))|
\geqslant k-|I\setminus U|-|J\setminus V|\geqslant n.$$
By \eqref{eq:invboth}, $\varphi(Z)=Y+Y$ and $\varphi(\pi(z))=X+Y$ have unique representations in $U'+V'$. Taking $w=Z$ and $I=J=Y$, we have
$$|Y\setminus U|+|Y\setminus V|=k-n.$$
Since $V\setminus V_0\subseteq Y$ by \eqref{eq:invboth}, it follows from \eqref{eq:invk} that
\begin{equation}\label{eq:invout}
I\subseteq U\quad(I\in U'\setminus\{Y\}),\qquad
J\subseteq V_0\quad(J\in V'\setminus\{Y\}).
\end{equation}

Let $X=Y$. Put $N=K\cap\operatorname{Stab}(V_0\cap Y)$. Since
$$|V_0\cap Y|=|V\cap Y|-n=|Y\setminus U|,$$
by \eqref{eq:invboth},
$$Z-(V_0\cap Y)=\pi(z)-(V_0\cap Y)=Y\setminus U.$$
Thus $\pi(a-b)=\pi(z)-Z\in N$ and by \eqref{eq:invout},
$$V_0+N=V_0,\qquad U+N=U.$$
By \eqref{eq:ks} and \eqref{eq:minpair}, $|D|\geqslant3$. Take $c\in A\cap B$ with $2c\in D\setminus Z$. Since every $J\in V\setminus V_0$ satisfies $J+J=Z$, we have $\pi(c)\in V_0$. For $l\in N$, take $c'\in A$ with $\pi(c')=\pi(c)+l$. Since $\pi(2c-c')=\pi(c)-l\in V_0$, we have $2c-c'\in B$. As $2c\notin S$, we have $2(c'-c)=0$. Thus
$$\pi^{-1}(l)=c'-c+H\subseteq G[2],\qquad \pi^{-1}(N)\subseteq G[2].$$
Hence $a-b\in G[2]$. If $a\neq b$, then $a+(a-b)=b\in A$. Applying \eqref{eq:invb} to $a-b$, we have $a=b+(a-b)\notin A$, a contradiction.
Thus $a=b$ and $\pi(z)=Z$. Since $z+G[2]\subseteq A+B$, we have $Z\subseteq A+B$.
Suppose that $M\neq G$. Since $Z\subseteq D$ and $\varphi(Z)=Y+Y$ has a unique representation, we have $Z\subseteq 2\cdot\pi^{-1}(Y)$. Thus $M[2]\neq M$. By \eqref{eq:invk}, \eqref{eq:invout} and Lemma \ref{lem:outer} applied to $M$, we have
$$A_{\pi^{-1}(I)}-A_{\pi^{-1}(I)}\subseteq M[2]\quad\text{for some } I\in (U'\cap V')\setminus\{Y\}.$$
Since $H\subseteq M[2]$, by \eqref{eq:invout},
$$k=|U\cap I|\leqslant|\pi(M[2])|<|\pi(M)|=k,$$
a contradiction.

Let $M=G$. Then $Y=Q$. By \eqref{eq:invb}, $A\cap(a+G[2])=\{a\}$. Since $R+N\subseteq U$ and $\pi^{-1}(N)\subseteq G[2]$, we have $N=\{0\}$.
If $w\in Q\setminus(U+V_0)$, then
$$w-V_0=Q\setminus U=Z-V_0.$$
Thus $w-Z\in N$ and $w=Z$. Since $\pi^{-1}(U+V_0)\subseteq A+B$ and $Z\subseteq A+B$, we have $A+B=G$.
Take a subgroup $L$ of index $2$ in $G$. Put $I=a+L$ and $J=G\setminus I$. Since $D\subseteq 2\cdot G\subseteq L$, we have $G\setminus L\subseteq S$. Since $\nu(2a)=1$, we have
$$A_J\cap(2a-B_J)=\emptyset,\qquad |A_J|+|B_J|\leqslant|L|.$$
By \eqref{eq:lev} applied to $A_I-a,B_I-a$ in $L$,
$$|S|\geqslant |L|+|A_I\mathbin{\widehat{+}}B_I|
\geqslant |L|+|A_I|+|B_I|-3\geqslant|A|+|B|-3,$$
contrary to \eqref{eq:minpair}.

Let $X\neq Y$. Identify $Q/K$ with $G/M$. Since $Y+Y$ has a unique representation in $U'+V'$, by \eqref{eq:lev} in $G/M$ and \eqref{eq:invk},
$$Y+Y\notin U'\mathbin{\widehat{+}}V',\qquad
|(U'+V')\setminus(U'\mathbin{\widehat{+}}V')|\leqslant2.$$
Put $P=(U'+V')\setminus(U'+Y)$. Since $Y\in U'$, we have
$$|P|=|V'|-1,\qquad |P\setminus(U'\mathbin{\widehat{+}}V')|\leqslant1.$$
If $I\in U'$, $J\in V'$ and $I+J\in P$, then $J\neq Y$ and $B_J=J$ by \eqref{eq:invout}. Thus $|S\cap(I+J)|\geqslant|M|-1$, with $I+J\subseteq S$ if $I\neq J$. Hence
$$\sum_{W\in P}|S\cap W|\geqslant |M|(|V'|-1)-1=|B|-|B_Y|-1.$$
Since $\mu(A_X,B_Y)=1$, by \eqref{eq:ks},
$$|S\cap(X+Y)|\geqslant|A_X+B_Y|\geqslant|A_X|+|B_Y|-1.$$
For $I\in U'\setminus\{X\}$, we have $(A_I\setminus\{b\})+b\subseteq S\cap(I+Y)$. Thus
$$|S|\geqslant |B|-|B_Y|-1+|A_X|+|B_Y|-1+|A|-|A_X|-1
=|A|+|B|-3,$$
contrary to \eqref{eq:minpair}. This proves \eqref{eq:invgoal}.

If $R\in U_0$, then $T\notin V_0$ and $U_0\cap(\pi(z)-V)=\{R\}$, contrary to \eqref{eq:invgoal}. Thus $R\notin U_0$. The proof of \eqref{eq:invgoal} does not use the minimality of $|B|$. Interchanging $A$ and $B$, we have $T\notin V_0$. Since $t$ was arbitrary, the result follows from \eqref{eq:invgoal} and the corresponding implication for $V_0$.
\end{proof}

By Proposition \ref{pro:isolated}, $|A\cap(a+G[2])|+|B\cap(b+G[2])|=2$. Since $\nu(a+b)=1$, for $X\in G/G[2]$ with $a\notin X$,
$$|A_X|+|B_{a+b-X}|\leqslant |G[2]|.$$
Hence
\begin{equation}\label{eq:invgap}
|G|-|A|-|B|\geqslant |G[2]|-2.
\end{equation}

\section{Sums with only diagonal representations}
\begin{lem}\label{lem:erased}
Let $H=\{0,t\}$ be a subgroup of order $2$ of $G$. If $\nu(d)=1$ for each $d\in D\cap\pi^{-1}(E)$, then $|E|\leqslant1$. If $\nu(d)=1$ for each $d\in D$, then $E=\emptyset$.
\end{lem}
\begin{proof}
Suppose that $E\neq\emptyset$ and $\nu(d)=1$ for $d\in D\cap\pi^{-1}(E)$. By \eqref{eq:nested}, $B\subseteq A$. Put $e=|E|$, $\delta=|U|+|V|-|\pi(S)|$ and $I_Z=U\cap(Z-V)$ for $Z\in E$. By Lemma \ref{lem:involution} and \eqref{eq:invsingle},
$$2\leqslant\mu(U,V)\leqslant |I_Z|=\sum_{d\in Z\cap D}\nu(d)=|Z\cap D|\leqslant2.$$
Hence $\mu(U,V)=2$, $|I_Z|=2$ and $Z\subseteq D$. By \eqref{eq:invmu}, Lemma \ref{lem:involution}, \eqref{eq:minpair} and \eqref{eq:invcount},
$$\delta=2+\min\{e,2\},\qquad |F|\leqslant |U_0|+|V_0|+\delta-4.$$

Let $X\subseteq U\setminus U_0$, $Y\subseteq V\setminus V_0$ and $|X\cap Y\cap I_Z|=1$ for some $Z\in E$. By \eqref{eq:invsingle}, $Z$ has a unique representation in $(U_0\cup X)+(V_0\cup Y)$. By \eqref{eq:invfull} and \eqref{eq:lev} in $G/H$,
$$|F|+|(X\mathbin{\widehat{+}}Y)\setminus F|
\geqslant |(U_0\cup X)\mathbin{\widehat{+}}(V_0\cup Y)|
\geqslant |U_0|+|V_0|+|X|+|Y|-3.$$
Hence
\begin{equation}\label{eq:erasedadd}
|(X\mathbin{\widehat{+}}Y)\setminus F|\geqslant |X|+|Y|+1-\delta.
\end{equation}

Suppose that $e\geqslant2$. Take $x\in I_Z$, $y\in I_{Z'}$, where $Z,Z'\in E$ and $Z\neq Z'$. Taking $X=Y=\{x,y\}$, we have
$$|F|=|U_0|+|V_0|,\qquad x+y\notin F.$$
Put $C=V\setminus V_0$. If $w\in C\cap U_0$, then $w+x,w+y\in F$ by \eqref{eq:invfull}, contrary to \eqref{eq:erasedadd} with $X=\{x,y\}$ and $Y=\{x,y,w\}$. Since $B\subseteq A$, we have $C\subseteq U\setminus U_0$. Put $W=(U\setminus U_0)\setminus C$. Then
\begin{equation}\label{eq:erasedsize}
|\pi(S)\setminus F|=2|C|+|W|-4.
\end{equation}

Let $c,c'\in C$ with $c\neq c'$. If $Z\in E\setminus\{2c,2c'\}$, take $x\in I_Z$. By \eqref{eq:erasedadd} with $X=Y=\{x,c,c'\}$,
$$|\{x+c,x+c',c+c'\}\setminus F|\geqslant3.$$
If $E\subseteq\{2c,2c'\}$, then $2c,2c'\in E$ and $2c\neq2c'$. By \eqref{eq:erasedadd} with $X=Y=\{c,c'\}$, $c+c'\notin F$. Thus
$$C\mathbin{\widehat{+}}C\subseteq\pi(S)\setminus F.$$

For $Z\in E$, put $W_Z=\{w\in W:(w+I_Z)\cap F\neq\emptyset\}$. If $w\in W_Z\cap W_{Z'}$ for distinct $Z,Z'\in E$, take $x\in I_Z$, $y\in I_{Z'}$ with $w+x,w+y\in F$. By \eqref{eq:erasedadd} with $X=\{x,y,w\}$ and $Y=\{x,y\}$,
$$1\geqslant |\{x+y,w+x,w+y\}\setminus F|\geqslant2,$$
a contradiction. Hence $\sum_{Z\in E}|W_Z|\leqslant |W|$. Take $Z\in E$ with $2|W_Z|\leqslant |W|$ and write $I_Z=\{x,y\}$. Put $L=(C\setminus I_Z)\cup(W\setminus W_Z)$. Then
$$(L+x)\cup(L+y)\cup\{x+y\}\subseteq\pi(S)\setminus F.$$
For $i\in L\cup I_Z$, write $A_i=\{a_i\}$. By \eqref{eq:invsingle},
$$a_x,a_y\in B,\qquad 2x=2y=Z,\qquad 2a_x-2a_y=t.$$
If $i+x=j+y$ for some $i,j\in L$, then $i+y=j+x$. Since $i+x,i+y\notin F$,
$$a_i+a_x=a_j+a_y,\qquad a_i+a_y=a_j+a_x.$$
Thus $2a_x=2a_y$, a contradiction. Since $x,y\notin L$, by \eqref{eq:erasedsize},
$$2|C|+|W|-4\geqslant 2|L|+1
=2|C|+2|W|-2|W_Z|-3\geqslant2|C|+|W|-3,$$
a contradiction.

Thus $E=\{Z\}$ and $\delta=3$. Suppose that $\nu(d)=1$ for each $d\in D$. By \eqref{eq:ks} and \eqref{eq:minpair}, $|D|\geqslant3$. Take $a'\in A\cap B$ with $2a'\in D\setminus Z$. By Proposition \ref{pro:isolated}, $y=\pi(a')\in (U\setminus U_0)\cap(V\setminus V_0)$. Since $y\notin I_Z$, taking $x\in I_Z$ and $X=Y=\{x,y\}$ in \eqref{eq:erasedadd}, we have
$$1\geqslant|\{x+y\}\setminus F|\geqslant2,$$
a contradiction.
\end{proof}

\begin{pro}\label{pro:repeated}
For each $d\in D$, we have $\nu(d)=1$.
\end{pro}
\begin{proof}
Suppose that $\nu(d)\geqslant2$ for some $d\in D$. Take $d$ with
$$v=\nu(d)=\min\{\nu(c):c\in D,\ \nu(c)\geqslant2\}.$$
Write $P_d=\{x\in A\cap B:2x=d\}$. Then $|P_d|=v$. Take $t\in(P_d-P_d)\setminus\{0\}$. Put $H=\{0,t\}$, $Q=G/H$ and let $\pi:G\longrightarrow Q$ be the natural homomorphism. Write
$$m=|U\setminus U_0|,\quad n=|V\setminus V_0|,\quad
\delta=|U|+|V|-|\pi(S)|,\quad e=|E|,\quad r=\mu(U,V).$$

Since $t\in P_d-P_d$, we have $\pi(d)\in U_0+V_0$.
If $X\in U$, $Y\in V$, $X+Y=\pi(d)$ and either $X\in U_0$ or $Y\in V_0$, then $d\in A_X+B_Y$. Hence $X=Y$ and $X\cap P_d\neq\emptyset$. If $X\in U_0\cap V_0$ and $X+X=\pi(d)$, then $X\subseteq P_d$. By Proposition \ref{pro:isolated},
$$\begin{aligned}
4&\leqslant\mu(U_0,V)+\mu(U,V_0)\\
&\leqslant|U_0\cap(\pi(d)-V)|+|U\cap(\pi(d)-V_0)|\leqslant v.
\end{aligned}$$
By \eqref{eq:invfull} and \eqref{eq:lev} in $Q$,
$$\begin{aligned}
2|F|&\geqslant |U_0|+|V|+|U|+|V_0|-\mu(U_0,V)-\mu(U,V_0)-4\\
&\geqslant2|U_0|+2|V_0|+m+n-v-4.
\end{aligned}$$
By \eqref{eq:minpair} and \eqref{eq:invcount}, $|F|\leqslant |U_0|+|V_0|+\delta-4$. Thus
\begin{equation}\label{eq:repsingle}
m+n\leqslant 2\delta+v-4.
\end{equation}

If $e\geqslant2$, then by Lemma \ref{lem:erased}, there is a $c\in D\cap\pi^{-1}(E)$ with $\nu(c)\geqslant2$. For $Z\in E$, by \eqref{eq:invsingle},
$$U\cap(Z-V)\subseteq(U\setminus U_0)\cap(V\setminus V_0),\qquad
|U\cap(Z-V)|=\sum_{x\in D\cap Z}\nu(x).$$
Since these sets $U\cap(Z-V)$ are pairwise disjoint, by the choice of $d$, \eqref{eq:repsingle} and \eqref{eq:invmu},
$$2v+2r\leqslant2\nu(c)+2(e-1)r\leqslant m+n\leqslant 2\delta+v-4\leqslant2r+v,$$
a contradiction. Thus $e\leqslant1$.

Put $K=\operatorname{Stab}(U+V)$, $k=|K|$, $M=\pi^{-1}(K)$ and
$$\rho=|A+M|-|A|+|B+M|-|B|.$$
By Lemma \ref{lem:involution}, $|U|+|V|-|U+V|=\delta-e\geqslant2$. By Kneser's theorem,
\begin{equation}\label{eq:repk}
|U+K|-|U|+|V+K|-|V|=k-\delta+e\leqslant k-2.
\end{equation}
Thus by \eqref{eq:repsingle},
\begin{equation}\label{eq:reprho}
\rho=2(k-\delta+e)+m+n\leqslant 2k+v-4+2e\leqslant 2k+v-2.
\end{equation}

Suppose that $M=G$. Put $P=G[2]$ and $p=|P|$. By \eqref{eq:invgap} and \eqref{eq:reprho},
$$p-2\leqslant|G|-|A|-|B|=\rho-2k\leqslant v-4+2e\leqslant p-2.$$
Thus $v=p$ and $e=1$. Write $E=\{Z\}$. If $c\in Z\cap D$ and $\nu(c)\geqslant2$, then $\nu(c)=p$ by the choice of $d$. Thus $P_c=\{x\in A\cap B:2x=c\}$ is a coset of $P$, contrary to \eqref{eq:invsingle}. Hence $\nu(c)=1$ for each $c\in Z\cap D$.
Since $Z\cap D\neq\emptyset$, by Proposition \ref{pro:isolated}, $Z\subseteq A+B$. Thus $Z\subseteq D$.
Take $x,y\in A\cap B$ with $Z=\{2x,2y\}$. Then $x+P\neq y+P$ and
$$2x-(x+P)=x+P,\qquad 2x-(y+P)=y+P.$$
By Proposition \ref{pro:isolated},
$$|A_I|+|B_{2x-I}|=2\qquad(I=x+P,\ y+P).$$
For $I\in G/P$ with $I\neq x+P,y+P$, since $\nu(2x)=1$, we have $|A_I|+|B_{2x-I}|\leqslant p$. Hence
$$p-2=|G|-|A|-|B|\geqslant2(p-2),$$
contrary to $p=v\geqslant4$.

Let $M\neq G$. Put $P=M[2]$, $2l=|P|$, $X=a+M$, $Y=b+M$ and $z=a+b$, where $\nu(a+b)=1$.
Since $H\subseteq P$, by Proposition \ref{pro:isolated},
$$|\pi(a+P)\setminus U|=|\pi(b+P)\setminus V|=l-1.$$
By \eqref{eq:repk},
\begin{equation}\label{eq:repl}
2l-2\leqslant |U+K|-|U|+|V+K|-|V|\leqslant k-2.
\end{equation}
Thus $2l\leqslant k$.
For $J\in G/P$ with $J\subseteq X$ and $J\neq a+P$, we have $|A_J|+|B_{z-J}|\leqslant2l$. Since $|A_{a+P}|=|B_{b+P}|=1$,
\begin{equation}\label{eq:repanchor}
|X\setminus A|+|Y\setminus B|
=4k-|A_X|-|B_Y|\geqslant 2k+2l-2.
\end{equation}

For $I\in G/M$, let $v_I=|I\cap P_d|$ and put $\mathcal I=\{I\in G/M:v_I>0\}$.
For $I\in\mathcal I$, we have $d-I=I$ and $v_I\leqslant2l$. Since $A_I\cap(d-B_I)=I\cap P_d$,
\begin{equation}\label{eq:repblock}
|I\setminus A|+|I\setminus B|
=4k-|A_I|-|B_I|\geqslant 2k-v_I\geqslant v_I.
\end{equation}
If $X\neq Y$ and $X,Y\in\mathcal I$, then $A_Y\cap(z-B_X)=\emptyset$ and
$$|Y\setminus A|+|X\setminus B|\geqslant2k\geqslant v_X+v_Y.$$
By \eqref{eq:repanchor} and \eqref{eq:repblock} for $I\in\mathcal I\setminus\{X,Y\}$, we have $\rho\geqslant2k+2l-2+v$, contrary to \eqref{eq:reprho}.
Hence $|\mathcal I\cap\{X,Y\}|\leqslant1$. By \eqref{eq:reprho}, \eqref{eq:repanchor} and \eqref{eq:repblock},
$$\begin{aligned}
2k+v-2&\geqslant\rho\geqslant 2k+2l-2+\sum_{I\in\mathcal I\setminus\{X,Y\}}(2k-v_I)\\
&\geqslant 2k+2l-2+\sum_{I\in\mathcal I\setminus\{X,Y\}}v_I\geqslant2k+v-2.
\end{aligned}$$
Thus, interchanging $A,B$ if necessary, we have $v_X=2l$ and $v_I=k$ for $I\in\mathcal I\setminus\{X,Y\}$.
Since $|A_{a+P}|=1$ and $v_X=|P|\geqslant2$, the coset $X\cap P_d$ of $P$ is distinct from $a+P$.

Suppose that $\mathcal I=\{X\}$. Then $v=2l$. By \eqref{eq:repanchor} and \eqref{eq:reprho},
$$\rho=|X\setminus A|+|Y\setminus B|.$$
Let $U',V'$ be the images of $A,B$ in $G/M$. Then
$$A_I=I\quad(I\in U'\setminus\{X\}),\qquad B_J=J\quad(J\in V'\setminus\{Y\}).$$
If $X\neq Y$, then $B_X=X$, so $d-a\in B_X$. Since $d\notin S$, we have $a\in P_d$, a contradiction. Thus $X=Y$. By Kneser's theorem, $|U'+V'|\geqslant|U'|+|V'|-1$. By Lemma \ref{lem:outer} applied to $M$,
$$M=A_I-A_I\subseteq M[2]\quad\text{for some } I\in(U'\cap V')\setminus\{X\},$$
contrary to $|M|=2k\geqslant4l$.

Thus $\mathcal I\setminus\{X,Y\}\neq\emptyset$.
Since $v_I\leqslant2l\leqslant k$, we have $k=2l$. By \eqref{eq:repl},
$$\pi(Y\setminus(b+P))\subseteq V.$$
Since $|M|=2|P|$,
$$X\setminus(a+P)=X\cap P_d\subseteq A.$$
Take $b'\in B\cap(Y\setminus(b+P))$. Then $z-b'\in X\setminus(a+P)\subseteq A$, contrary to $\nu(z)=1$.
\end{proof}

\begin{pro}\label{pro:transversal}
We have $|G[2]|=2$ and the natural homomorphism from $G$ onto $G/G[2]$ is injective on each of $A,B,G\setminus(-S)$.
\end{pro}
\begin{proof}
Take any $t\in G[2]\setminus\{0\}$. Put $H=\{0,t\}$, $Q=G/H$, $q=|Q|$ and let $\pi:G\longrightarrow Q$ be the natural homomorphism. Write
$$r=|U|,\quad s=|V|,\quad d=r+s-|\pi(S)|.$$
By \eqref{eq:minpair} and \eqref{eq:invcount},
\begin{equation}\label{eq:trcost}
|F|\leqslant |U_0|+|V_0|+d-4.
\end{equation}
By Proposition \ref{pro:repeated} and Lemma \ref{lem:erased}, $E=\emptyset$.
By Proposition \ref{pro:isolated}, $R\notin U_0$ and $T\notin V_0$. Since $\nu(a+b)=1$,
\begin{equation}\label{eq:trunique}
R+T\notin(U_0+V)\cup(U+V_0).
\end{equation}
We claim that
\begin{equation}\label{eq:trfull}
(U_0+V)\cup(U+V_0)\subseteq F.
\end{equation}
In fact, if $X\in U_0$ and $Y\in V$, then $X+Y=A_X+B_Y$.
If $z\in(X+Y)\setminus S$, then $z\in D$ and $\nu(z)=1$. By Proposition \ref{pro:isolated}, $|A_X|=1$, a contradiction. Similarly, $U+V_0\subseteq F$.

For a proper subgroup $K$ of $Q$, put $k=|K|$, $M=\pi^{-1}(K)$ and write
$$\delta_K(P)=|P+K|-|P|\qquad(P\subseteq Q).$$
Put $X=R+K$ and $Y=T+K$. Identifying $G/M$ with $Q/K$, we have
\begin{equation}\label{eq:trlocal}
\begin{aligned}
|F\cap(X+Y)|&\geqslant |S\cap\pi^{-1}(X+Y)|-k\\
&\geqslant |U\cap X|+|U_0\cap X|+|V\cap Y|+|V_0\cap Y|-k-3.
\end{aligned}
\end{equation}
In fact, $\mu(A_X,B_Y)=1$. If $X\neq Y$, then $A_X+B_Y\subseteq S$ and we apply \eqref{eq:ks}. If $X=Y$, then we apply \eqref{eq:lev} to $A_X-a,B_X-a$ in $M$.

Suppose that $U+V\neq Q$. Let $K=\operatorname{Stab}(U+V)$.
By Lemma \ref{lem:involution}, $d\geqslant2$. By Kneser's theorem,
\begin{equation}\label{eq:truv}
\delta_K(U)+\delta_K(V)=k-d.
\end{equation}
Let $U',V'$ be the images of $U,V$ in $Q/K$. Put $X=R+K$, $Y=T+K$ and
$$I=\{i\in U':X+Y-i\notin V'\},\qquad
J=\{j\in V':X+Y-j\notin U'\}.$$
For $i\in U'\setminus(I\cup\{X\})$, by \eqref{eq:trunique},
$$R+T-(U_0\cap i)\subseteq(X+Y-i)\setminus V.$$
Thus
$$\begin{aligned}
\sum_{i\in U'\setminus(I\cup\{X\})}|U_0\cap i|&\leqslant\delta_K(V)-|Y\setminus V|,\\
\sum_{j\in V'\setminus(J\cup\{Y\})}|V_0\cap j|&\leqslant\delta_K(U)-|X\setminus U|.
\end{aligned}$$
For $J'\subseteq J$, since $X+Y$ has a unique representation in $U'+(J'\cup\{Y\})$, by \eqref{eq:ks},
$$|(U'+J')\setminus(U'+Y)|\geqslant |J'|.$$
By Hall's theorem, for each $j\in J$, take $i_j\in U'$ such that the $i_j+j$ are distinct and do not belong to $U'+Y$.
By \eqref{eq:trfull}, \eqref{eq:trlocal} and \eqref{eq:truv},
$$\begin{aligned}
|F|&\geqslant |F\cap(X+Y)|+\sum_{i\in I}|F\cap(i+Y)|+\sum_{j\in J}|F\cap(i_j+j)|\\
&\geqslant |F\cap(X+Y)|+\sum_{i\in I}|U_0\cap i|+\sum_{j\in J}|V_0\cap j|\\
&\geqslant |U_0|+|V_0|+k-3-\delta_K(U)-\delta_K(V)\\
&=|U_0|+|V_0|+d-3,
\end{aligned}$$
contrary to \eqref{eq:trcost}. Thus $\pi(S)=Q$.

Suppose that $U_0\neq\emptyset$. Put $K=\operatorname{Stab}(U_0+V)$. By \eqref{eq:trunique}, $K\neq Q$ and $(U_0+V)\cap(X+Y)=\emptyset$, where $X=R+K$ and $Y=T+K$.
Since $R+T-(V_0\setminus Y)\subseteq Q\setminus(U\cup X)$, we have
$$|U\cap X|\geqslant k-(q-r)+|V_0\setminus Y|.$$
By Kneser's theorem, \eqref{eq:trfull} and \eqref{eq:trlocal},
$$\begin{aligned}
|F|&\geqslant |U_0+V|+|F\cap(X+Y)|\\
&\geqslant |U_0|+s+\delta_K(V)-k\\
&\quad+k-(q-r)+|V_0\setminus Y|+k-\delta_K(V)+|V_0\cap Y|-k-3\\
&=|U_0|+|V_0|+d-3,
\end{aligned}$$
contrary to \eqref{eq:trcost}. Similarly, $V_0=\emptyset$. Thus
for each subgroup $H$ of order $2$,
$$U_0=V_0=\emptyset,\qquad S+H=G.$$
Hence $(A-A)\cap G[2]=(B-B)\cap G[2]=\{0\}$. By \eqref{eq:minpair},
$$|G|/2\leqslant|S|<|A|+|B|\leqslant2|G|/|G[2]|.$$
Since $|G|$ is even, $|G[2]|=2$. Since $S+G[2]=G$, each coset of $G[2]$ contains at most one element of $G\setminus(-S)$.
\end{proof}

\section{Proof of Theorem \ref{thm:main}}
By Proposition \ref{pro:repeated} and \eqref{eq:nested}, $B\subseteq A$. Put $C=G\setminus(-S)$. By Proposition \ref{pro:transversal},
$$G[2]=\{0,\tau\},\quad \tau\neq0,\qquad F\cap(F+\tau)=\emptyset\quad(F=A,B,C).$$
Put $Q=2\cdot G$, $q=|Q|=|G|/2$. Since $G$ is not cyclic and its Sylow $2$-subgroup is cyclic, $Q$ is not cyclic.
Taking $x\in B$ with $2x\in D$ and replacing $A,B,C$ by $A-x,B-x,C+2x$, respectively, we have $0\in A\cap B\cap C$. Thus
\begin{equation}\label{eq:signtotal}
|A|+|B|+|C|\geqslant2q+4,\qquad
a+b+c=0,\ a\in A,\ b\in B,\ c\in C\quad\Longrightarrow\quad a=b.
\end{equation}
Put $G_0=Q$, $G_1=G\setminus Q$. For $F=A,B,C$ and $i\in\mathbb Z_2$, put $F_i=F\cap G_i$. If $q$ is odd, then $G=Q\oplus\langle\tau\rangle$. In this case identify $G_i$ with $Q$ by $x\mapsto x-i\tau$, and write $F_i$ for the image of $F\cap G_i$. Then
$$B_i\subseteq A_i,\qquad
\begin{cases}
F_0\cap F_1=\emptyset,&2\nmid q,\\
F_i\cap(F_i+\tau)=\emptyset,&2\mid q.
\end{cases}$$
For $i,j\in\mathbb Z_2$, put
$$d_{ij}=|A_i|+|B_j|+|C_{i+j}|-q.$$
If $0\in A_i+B_j+C_{i+j}$, then by \eqref{eq:signtotal}, $i=j$ and
$$(A_i+B_i)\cap(-C_0)\neq\emptyset,\qquad
(A_i\mathbin{\widehat{+}}B_i)\cap(-C_0)=\emptyset.$$
Since $|2\cdot B_i|=|B_i|$, we have $\mu(A_i,B_i)=1$. By \eqref{eq:lev} in $Q$, after translating both sets into $Q$ by the same element,
\begin{equation}\label{eq:signthree}
0\in A_i+B_j+C_{i+j}\quad\Longrightarrow\quad i=j,\quad d_{ii}\leqslant3.
\end{equation}
In particular, $d_{00}\leqslant3$. By \eqref{eq:signtotal}, $|A_1|+|B_1|+|C_1|\geqslant q+1$. Since $0\in A_0\cap B_0\cap C_0$ and $A_1\cap G[2]=\emptyset$, we have
$$A_1\cap(-B_1)=A_1\cap(-C_1)=B_1\cap(-C_1)=\emptyset.$$
Thus $A_1,B_1,C_1$ are nonempty.

\begin{lem}\label{lem:signperiod}
If $0\notin A_i+B_j+C_{i+j}$ and $d_{ij}\geqslant1$, then $\operatorname{Stab}(A_i+B_j)=\{0\}$.
\end{lem}
\begin{proof}
Write
$$U=A_i,\quad V=B_j,\quad W=C_{i+j},\qquad
U'=A_{i+1},\quad V'=B_{j+1},\quad W'=C_{i+j+1}.$$
Suppose that $K=\operatorname{Stab}(U+V)\neq\{0\}$. Put $k=|K|$, $R=Q/K$, $n=q/k$ and let $\pi:G\longrightarrow G/K$ be the natural homomorphism. If $q$ is odd, we identify $Q/K$ with its image in $G/K$. Write
$$X=\pi(U),\quad Y=\pi(V),\quad Z=\pi(W),\qquad
X'=\pi(U'),\quad Y'=\pi(V').$$
For $s\in G/K$ and $F\subseteq G$, put $F_s=F\cap s$. Write
$$x=|X|,\quad y=|Y|,\quad z=|Z|,\qquad
u=kx-|U|,\quad v=ky-|V|,\quad w=kz-|W|.$$
Since $U+V+K=U+V$, we have $0\notin X+Y+Z$. By Kneser's theorem,
$$n\geqslant|X+Y|+z\geqslant x+y+z-1,\qquad
k(x+y+z)\geqslant |U|+|V|+|W|=q+d_{ij}.$$
Hence
\begin{equation}\label{eq:signholes}
x+y+z=n+1,\qquad u+v+w=k-d_{ij}\leqslant k-1.
\end{equation}

Let $q$ be odd. If $i\neq j$, then $U\cap V=\emptyset$. By \eqref{eq:signholes}, $X\cap Y=\emptyset$. Since $V'\subseteq U$, we have $Y'\cap Y=\emptyset$.
Suppose that $i=j$ and $s\in Y'\cap Y$. Then $i=j=1$, $V\subseteq U$ and $V'\subseteq U'$. Since $s\in Y\subseteq X$ and $0\notin X+Y+Z$,
$$X\cap(-s-Z)=\emptyset,\qquad |R\setminus(X\cup(-s-Z))|=y-1.$$
Put $T=R\setminus(X\cup(-s-Z))$ and take $b\in V'_s$. Since $U'\cap U=\emptyset$ and $s\notin-s-Z$, by \eqref{eq:signtotal},
$$\sum_{l\in X}|U'_l|\leqslant u,\qquad
\sum_{l\in-s-Z}|U'_l|\leqslant\sum_{l\in-s-Z}(k-|W_{-s-l}|)=w.$$
Since $W'\cap W=\emptyset$ and $(b+U)\cap(-W')=\emptyset$,
$$\sum_{l\in Z}|W'_l|\leqslant w,\qquad
\sum_{l\in-s-X}|W'_l|\leqslant u.$$
Taking $b'\in V_s$, we have $(b'+U')\cap(-W')=\emptyset$. Hence
$$|U'_l|+|W'_{-s-l}|\leqslant k\qquad(l\in T).$$
Since $V'\subseteq U'$, we have
$$|U'|+|V'|+|W'|\leqslant 2(y-1)k+3(u+w).$$
As $x\geqslant y$, $z\geqslant1$ and $x-y+z=n+1-2y$ is even, by \eqref{eq:signholes},
$$|A|+|B|+|C|\leqslant 2q-(x-y+z)k+2(u+w)-v<2q,$$
contrary to \eqref{eq:signtotal}.

Thus $Y'\cap Y=\emptyset$ if $q$ is odd.

Let $q$ be even. Then $\tau\in Q$. If $k$ is even, then $\tau\in K$ and $u,v,w\geqslant k/2$, contrary to \eqref{eq:signholes}. Thus $k$ is odd. Put $\eta=\pi(\tau)$. Then $\eta$ is the only element of order $2$ of $G/K$. For $s,s+\eta\in X$, we have $|U_s|+|U_{s+\eta}|\leqslant k$, contrary to $u<k$. Hence
$$X\cap(X+\eta)=Y\cap(Y+\eta)=Z\cap(Z+\eta)=\emptyset,\qquad x,y,z\leqslant n/2.$$
If $i\neq j$, then $Y'\subseteq X$. Suppose that $i=j$ and $s,s+\eta\in Y'$. Then $i=j=1$, $Y\subseteq X$ and $Y'\subseteq X'$. For each $l\in Z$, take $b\in V'_s$, $b'\in V'_{s+\eta}$. By \eqref{eq:signtotal},
$$|U'_{-s-l}|\leqslant k-|W_l|+\mathbf1_{\{-2s\}}(l),\qquad
|U'_{-s-l+\eta}|\leqslant k-|W_l|+\mathbf1_{\{-2s\}}(l).$$
Since $Z\cap(Z+\eta)=\emptyset$ and $|U'_a|+|U'_{a+\eta}|\leqslant k$ for $a\in R$, we have
$$|V'|\leqslant|U'|\leqslant (n/2-z)k+2w+2.$$
Since $(U+V')\cap(-W')=(V+U')\cap(-W')=\emptyset$, for $l\in X$,
$$|W'_{-s-l}|,\ |W'_{-s-l+\eta}|\leqslant k-|U_l|.$$
Hence
$$|W'|\leqslant (n/2-x)k+2u,\qquad |W'|\leqslant (n/2-y)k+2v.$$
If $z\geqslant2$, then $x\geqslant(n+1-z)/2$ and $1-2z+n/2-x\leqslant-3$. By \eqref{eq:signholes},
$$\begin{aligned}
|A|+|B|+|C|-2q
&\leqslant (1-2z+n/2-x)k+3w+u-v+4\\
&\leqslant-3k+3(k-1)+4=1.
\end{aligned}$$
If $z=1$, then $x=y=n/2$ and $|W'|\leqslant\min\{2u,2v\}\leqslant u+v$. Since $d_{00}\leqslant3$,
$$|A|+|B|+|C|=q+d_{00}+|U|+|V|+|W'|\leqslant2q+3.$$
Both contradict \eqref{eq:signtotal}. Hence $Y'\cap(Y'+\eta)=\emptyset$.

If $q$ is odd, then
$$\pi(B)=(Y+j\pi(\tau))\cup(Y'+(1-j)\pi(\tau)),\qquad Y\cap Y'=\emptyset.$$
If $q$ is even, then $\pi(B)=Y\cup Y'$ and $\pi(B)\cap(\pi(B)+\eta)=\emptyset$. Thus $|2\cdot\pi(B)|=|\pi(B)|$ in $G/K$. By Proposition \ref{pro:proj} applied to $A,B$ and $K$,
$$x+y+|X'|+|Y'|\geqslant 2n+2.$$
Put $d=|X'|+|Y'|-n$. By \eqref{eq:signholes},
\begin{equation}\label{eq:signexcess}
d\geqslant z+1.
\end{equation}

Take $l\in Z$ with $k-|W_l|\leqslant w/z$. There are at least $d$ pairs $(s,t)\in X'\times Y'$ with $s+t=-l$. For each such pair, fixing an element of $U'_s$ and then an element of $V'_t$, by \eqref{eq:signtotal},
$$\max\{|U'_s|,|V'_t|\}\leqslant
\begin{cases}
k-|W_l|+1,& i=j,\ s=t,\\
k-|W_l|,&\text{otherwise}.
\end{cases}$$
Since $|2\cdot Y'|=|Y'|$, there is at most one such pair with $s=t$. Taking $d$ pairs, we have
\begin{equation}\label{eq:signpair}
|U'|+|V'|\leqslant k(n+d-2d)+2dw/z+2=q+d(2w/z-k)+2.
\end{equation}

Put $R'=\pi(G_{i+j+1})$ if $q$ is even and $R'=R$ otherwise. Put $m=\max_{l\in R'}|W'_l|$. For any $l\in R'$, the number of pairs $(s,t)$ with $s+t=-l$ in $X\times Y'$ and $X'\times Y$, counted separately, is at least
$$x+|Y'|-n+|X'|+y-n=d-z+1\geqslant2.$$
For $(s,t)\in X\times Y'$ with $s+t=-l$, by \eqref{eq:signtotal}, $|W'_l|\leqslant k-|U_s|$ unless $i\neq j$ and $s=t$, in which case $|W'_l|\leqslant k-|U_s|+1$. Similarly, for $(s,t)\in X'\times Y$, the bounds are $k-|V_t|$ and $k-|V_t|+1$, respectively. If $i\neq j$, the two sets together contain at most one pair with $s=t$, since the corresponding elements of $\pi(B)$ have distinct doubles. Thus
\begin{equation}\label{eq:signmax}
2m\leqslant u+v+1.
\end{equation}

For $1\leqslant h\leqslant m$, put
$$T_h=\{l\in R':|W'_l|\geqslant h\},\quad
X_h=\{s\in X:k-|U_s|\geqslant h\},\quad
Y_h=\{t\in Y:k-|V_t|\geqslant h\}.$$
For $P\in\{X',Y'\}$, if $i\neq j$, write
$$L_h(P)=\{l+s:l\in T_h,\ s\in P,\ l\neq-2s\ \hbox{or}\ s\notin Y\cup Y'\}.$$
If $i=j$, put $L_h(P)=T_h+P$. Then
\begin{equation}\label{eq:signlayer}
X\cap(-L_h(Y'))\subseteq X_h,\qquad Y\cap(-L_h(X'))\subseteq Y_h.
\end{equation}
Suppose that $L_h(P)\neq T_h+P$. Then $i\neq j$ and $T_h\subseteq R$. Let $R''$ be the $R$-coset containing $P$ and put $J=R''\setminus(-L_h(P))$. Since $-R''=R''$, we have
$$0\in T_h+P+J,\qquad
l+s+a=0,\ l\in T_h,\ s\in P,\ a\in J\quad\Longrightarrow\quad s=a\in Y\cup Y'.$$
Since $|2\cdot (Y\cup Y')|=|Y\cup Y'|$, we have $\mu(P,J)=1$. By \eqref{eq:lev} in $R$ applied after a simultaneous translation,
$$n-|T_h|\geqslant |P\mathbin{\widehat{+}}J|\geqslant |P|+|J|-3.$$
Hence
\begin{equation}\label{eq:signrest}
L_h(P)\neq T_h+P\quad\Longrightarrow\quad |L_h(P)|\geqslant |P|+|T_h|-3.
\end{equation}

For $\emptyset\neq T\subseteq R'$, take $a\in X'$, $b\in Y'$ and $c\in T$. In $\mathbb Z_2\oplus R$ put
$$F=(\{0\}\times(X'-a))\cup(\{1\}\times(Y'-b)),\qquad F'=\{0\}\times(T-c).$$
Put $M=\operatorname{Stab}(F+F')$ and $e=|M\cap(\{0\}\times R)|$. Since $e$ divides $n$ and $|F+M|$ and $|F|>n$, we have $|F+M|\geqslant n+e$. Also $|F'+M|\geqslant|T|+|M|-e$. By Kneser's theorem,
\begin{equation}\label{eq:signkneser}
|T+X'|+|T+Y'|=|F+F'|\geqslant n+|T|.
\end{equation}

Put $z^{\prime}=\max\{2,z\}$. We show that
\begin{equation}\label{eq:signlayers}
|X_h|+|Y_h|\geqslant |T_h|+1-z^{\prime}\qquad(1\leqslant h\leqslant m).
\end{equation}
If $L_h(P)=T_h+P$ for both $P=X',Y'$, then by \eqref{eq:signholes}, \eqref{eq:signlayer} and \eqref{eq:signkneser},
$$|X_h|+|Y_h|\geqslant x+y+n+|T_h|-2n=|T_h|+1-z.$$
Suppose that $L_h(P)\neq T_h+P$ for some $P\in\{X',Y'\}$. Then $i\neq j$. If $|T_h|\geqslant3$, then $|L_h(X')|\geqslant|X'|$ and $|L_h(Y')|\geqslant|Y'|$ by \eqref{eq:signrest}. Thus by \eqref{eq:signrest} and \eqref{eq:signexcess},
$$|L_h(X')|+|L_h(Y')|\geqslant |X'|+|Y'|+|T_h|-3\geqslant n+|T_h|+z-z^{\prime}.$$
Hence \eqref{eq:signlayers} follows from \eqref{eq:signlayer}. If $|T_h|\leqslant2$, take $l\in T_h$. Of the above pairs with $s+t=-l$, at least one has $s\neq t$. Thus $|X_h|+|Y_h|\geqslant1\geqslant |T_h|+1-z^{\prime}$.

Let $z\geqslant2$. By \eqref{eq:signlayers} and \eqref{eq:signmax},
$$|W'|\leqslant u+v+(z-1)m\leqslant u+v+(z-1)(u+v+1)/2.$$
Since $w<k$ and $z\geqslant2$, by \eqref{eq:signholes}, \eqref{eq:signexcess} and \eqref{eq:signpair},
$$\begin{aligned}
|A|+|B|+|C|-2q
&\leqslant k-w+(z+1)(2w/z-k)+2+(z-1)(k-w)/2\\
&=2+(z+1)(2w/z-w/2-k/2)<2,
\end{aligned}$$
contrary to \eqref{eq:signtotal}.

Let $z=1$. Then $x+y=n$. If $q$ is even, then $x=y=n/2$, $|U'|\leqslant q/2$ and $|Y'|\leqslant n/2$. Taking the $d$ pairs in the proof of \eqref{eq:signpair}, we have
$$|V'|\leqslant (n/2-d)k+dw+1.$$
By \eqref{eq:signlayers}, $|W'|\leqslant u+v+m$. Hence by \eqref{eq:signholes}, \eqref{eq:signexcess} and \eqref{eq:signmax},
$$|A|+|B|+|C|-2q\leqslant(1-d)(k-w)+1+m\leqslant 1-(k-w)/2,$$
contrary to \eqref{eq:signtotal}.

Let $q$ be odd. Since $Y'\cap Y=\emptyset$, $|Y'|\leqslant x$. Since $U'\cap U=\emptyset$,
$$|U'|\leqslant k(n-x)+u.$$
Taking the $d$ pairs in the proof of \eqref{eq:signpair}, we have
$$|V'|\leqslant k(x-d)+dw+1.$$
Thus
\begin{equation}\label{eq:signone}
|U'|+|V'|\leqslant q-d(k-w)+u+1.
\end{equation}
If $i=j$, then by \eqref{eq:signlayer} for ordinary sums and \eqref{eq:signkneser}, $|X_h|+|Y_h|\geqslant|T_h|$. Thus $|W'|\leqslant u+v$.

Let $i\neq j$. Then $X\cap Y=\emptyset$ and $X\cup Y=R$. Since $|X'\cap Y'|\geqslant d\geqslant2$, take $a\in X'\cap Y'$. By \eqref{eq:signlayer},
$$(-T_h-a)\setminus\{a\}\subseteq X_h\cup Y_h.$$
If $|X_h|+|Y_h|<|T_h|$, then $|X_h|+|Y_h|=|T_h|-1$, $-2a\in T_h$ and $a\notin X_h\cup Y_h$. Since $a\in Y'\subseteq X$, we have
$$h\leqslant |W'_{-2a}|\leqslant k-|U_a|+1\leqslant h.$$
Thus for at most one $h$ we have $|X_h|+|Y_h|<|T_h|$, since $h=|W'_{-2a}|$. Hence
$$|W'|=\sum_{h=1}^m|T_h|\leqslant \sum_{h=1}^m(|X_h|+|Y_h|)+1\leqslant u+v+1.$$
In both cases, by \eqref{eq:signholes}, \eqref{eq:signexcess} and \eqref{eq:signone},
$$|A|+|B|+|C|-2q\leqslant (1-d)(k-w)+u+2\leqslant 1-v,$$
contrary to \eqref{eq:signtotal}.
\end{proof}

By Lemma \ref{lem:signperiod} and Kneser's theorem, if $0\notin A_i+B_j+C_{i+j}$, then $d_{ij}\leqslant1$. By \eqref{eq:signthree}, $d_{00},d_{11}\leqslant3$ and $d_{01},d_{10}\leqslant1$. By \eqref{eq:signtotal},
$$8\leqslant 2(|A|+|B|+|C|-2q)=d_{00}+d_{11}+d_{01}+d_{10}\leqslant8.$$
Thus $d_{00}=d_{11}=3$, $d_{01}=d_{10}=1$ and $0\in A_1+B_1+C_0$. Since $d_{00}=d_{11}$ and $d_{01}=d_{10}$,
$$|A_0|=|A_1|=a,\qquad |B_0|=|B_1|=b,\qquad |C_0|=|C_1|+2.$$
Write $c=|C_1|$. Then
$$a+b+c=q+1,\qquad b\leqslant a\leqslant q/2,\qquad c\leqslant(q-3)/2.$$
Hence $b\geqslant3$. Suppose that $c=1$. Then $a=b=q/2$, $q$ is even and $B_i=A_i$ for $i=0,1$. Write $C_1=\{w\}$. Since $(-w-A_1)\cap A_0=\emptyset$,
$$-w-A_1=Q\setminus A_0=A_0+\tau.$$
Hence
$$A_1\mathbin{\widehat{+}}A_1=-2w-(A_0\mathbin{\widehat{+}}A_0).$$
Since $S\cap Q=(A_0\mathbin{\widehat{+}}A_0)\cup(A_1\mathbin{\widehat{+}}A_1)$, we have $C_0=2w-C_0$. As $|C_0|=3$, there exists $x\in C_0$ with $2x=2w$. Thus $x\in w+G[2]\subseteq G_1$, a contradiction. Hence $c\geqslant2$.

Put $P=Q$ if $q$ is odd and $P=G_1$ otherwise. By Lemma \ref{lem:signperiod} and Kneser's theorem,
\begin{equation}\label{eq:signcommon}
A_0+B_1=A_1+B_0=P\setminus(-C_1),\qquad |A_0+B_1|=a+b-1.
\end{equation}

Take $b_1\in B_1$. By Lemma \ref{lem:signperiod}, $A_0+B_1-b_1$ is aperiodic. Since $Q$ is noncyclic,
$$\max_{s\in Q}\operatorname{ord}(s)\leqslant q/2<a+b-1=q-c\leqslant q-2.$$
Since $b\geqslant3$, $(A_0,B_1-b_1)$ is not of type (I) or (II) in \cite[Section 3]{LevK}. For type (III) or (IV), $a+b-1$ or $a+b$, respectively, is the order of a subgroup of $Q$. Since neither $a+b-1$ nor $a+b$ divides $q$, it is not of type (III) or (IV).
By \cite[Theorem 2]{LevK}, there exist a nontrivial proper subgroup $K$ of $Q$ and two $K$-cosets $R\subseteq Q$, $T\subseteq P$ such that $A_0\setminus R$ and $B_1\setminus T$ are unions of $K$-cosets, and $R+T$ has the unique representation $(R,T)$ in $\pi(A_0)+\pi(B_1)$, where $\pi:G\longrightarrow G/K$ is the natural homomorphism. Moreover, $(\pi(A_0),\pi(B_1))$ is elementary and
\begin{equation}\label{eq:signquot}
|\pi(A_0)+\pi(B_1)|=|\pi(A_0)|+|\pi(B_1)|-1.
\end{equation}
Let $q$ be even. If $|K|$ is even, then $\tau\in K$ and neither $A_0$ nor $B_1$ contains a $K$-coset. Hence $A_0\subseteq R$, $B_1\subseteq T$ and $|A_0+B_1|\leqslant|K|\leqslant q/2$, a contradiction. Thus $|K|$ is odd. If $I,I+\pi(\tau)\in\pi(A_0)$, one of these two cosets is contained in $A_0$, contrary to $A_0\cap(A_0+\tau)=\emptyset$. Similarly, $\pi(B_1)\cap(\pi(B_1)+\pi(\tau))=\emptyset$. As $B_0\subseteq A_0$, we have $|2\cdot\pi(B)|=|\pi(B)|$. Since $|\pi(A_0)|,|\pi(B_1)|\leqslant|Q/K|/2$, by \eqref{eq:signcommon} and \eqref{eq:signquot},
$$|\pi(A_1)+\pi(B_0)|=|\pi(A_0)|+|\pi(B_1)|-1<|Q/K|.$$
Thus $|\pi(A_1)|+|\pi(B_0)|\leqslant|Q/K|$. Hence
$$|\pi(A)|+|\pi(B)|\leqslant2|Q/K|,$$
contrary to Proposition \ref{pro:proj}.

Let $q$ be odd. Since $A_0\cap A_1=\emptyset$, we have $\pi(A_0)\cap\pi(A_1)\subseteq\{R\}$. If $\pi(B_0)\cap\pi(B_1)=\emptyset$, then $|2\cdot\pi(B)|=|\pi(B)|$ in $G/K$ and
$$|\pi(A_0)|+|\pi(A_1)|+|\pi(B_0)|+|\pi(B_1)|\leqslant2|Q/K|+1,$$
contrary to Proposition \ref{pro:proj} applied to $K$.

Since $B_0\subseteq A_0$, $B_1\subseteq A_1$ and $B_1\setminus T$ is a union of $K$-cosets,
$$\emptyset\neq\pi(B_0)\cap\pi(B_1)\subseteq\{R\}\cap\{T\}.$$
Thus $R=T$. Taking $x\in R$ and replacing $A_i,B_i,C_i$ by $A_i-x,B_i-x,C_i+2x$, respectively, for $i=0,1$, we have $R=T=K$. Put
$$X=\pi(A_0),\quad Y=\pi(B_1),\quad k=|K|.$$
Then
$$|X|=\lceil a/k\rceil\geqslant\lceil b/k\rceil=|Y|,\qquad
|\pi(A_1)|\geqslant |X|,\quad |\pi(B_0)|\geqslant |Y|.$$
Since $0\in\pi(B_0)\cap\pi(B_1)$, by \eqref{eq:signcommon} and \eqref{eq:signquot},
$$\begin{aligned}
|X|+|Y|-1=|X+Y|&\geqslant |X\cup\pi(A_1)|\\
&=|X|+|\pi(A_1)|-1\geqslant2|X|-1.
\end{aligned}$$
Since $\pi(B_0)\subseteq X$ and $Y\subseteq\pi(A_1)$, we have
$$\pi(B_0)=X,\quad\pi(A_1)=Y,\quad |X|=|Y|,\quad
X\cap Y=\{0\},\quad X+Y=X\cup Y.$$
If $|X|=1$, then $|A_0+B_1|\leqslant k\leqslant q/3$, a contradiction.

Since $0\in A_1+B_1+C_0$, take $y\in B_1$ with $-2y\in C_0$. If $y\notin K$, then $y+K\subseteq B_1\subseteq A_1$. Taking $t\in K\setminus\{0\}$, we have
$$2y=(y+t)+(y-t)\in A_1\mathbin{\widehat{+}}B_1,$$
a contradiction. Thus $y\in K$ and $C_0\cap K\neq\emptyset$. If $s\in X\cap(-X)$ and $s\neq0$, then $s\subseteq A_0$, $(-s)\cap B_0\neq\emptyset$ and $s\neq-s$. Hence $K\subseteq A_0\mathbin{\widehat{+}}B_0$, a contradiction. Similarly, $Y\cap(-Y)=\{0\}$. Since $0$ has a unique representation in $X+Y$, we have $X\cap(-Y)=\{0\}$. Thus
$$(X\cup Y)\cap(-(X\cup Y))=\{0\}.$$

Since $(X,Y)$ is elementary, one of the conditions (I)--(IV) in \cite[Section 3]{LevK} holds. Types (I) and (IV) are excluded by $|X|=|Y|\geqslant2$ and $\mu(X,Y)=1$, respectively. For type (III), since $0\in X+Y$, $X+Y$ is a nontrivial subgroup, a contradiction. For type (II), write
$$X=\{x+id:0\leqslant i<l\},\qquad Y=\{y+jd:0\leqslant j<l\},$$
where $l=|X|$ and the order of $d$ is at least $2l-1$. Since $0=0+0$ is the only representation of $0$, either $x=y=0$ or $x+(l-1)d=y+(l-1)d=0$. Thus $X=Y$, a contradiction. This completes the proof of Theorem \ref{thm:main}.

\section{Proofs of Theorem \ref{thm:counter} and Corollary \ref{cor:chowla}}

\begin{proof}[Proof of Theorem \ref{thm:counter}]
Let $G=(\mathbb Z_4)^d$, where $d\geqslant3$. Let $e_1,\ldots,e_d$ be the standard basis vectors of $G$. Put $e_0=0$ and
$$H=\{0,2\}^d,\qquad H_0=\{x\in H:x_1+\cdots+x_d=0\},$$
$$H_i=\{x\in H:x_i=0\},\qquad 1\leqslant i\leqslant d.$$
Since $x_d=-x_1-\cdots-x_{d-1}$ for $x\in H_0$, we have
$$|H_0|=|H_1|=\cdots=|H_d|=2^{d-1}.$$
Let
$$B_i=e_i+H_i,\qquad 0\leqslant i\leqslant d,$$
$$B=\bigcup_{i=0}^d B_i,\qquad
A=B\cup\left(G\setminus\bigcup_{i=0}^d(e_i+H)\right).$$
Since $e_0+H,\ldots,e_d+H$ are pairwise disjoint, we have
$$|B|=(d+1)2^{d-1},\qquad
|A|=4^d-(d+1)2^d+|B|=4^d-|B|.$$

Put $P=\{2e_i:0\leqslant i\leqslant d\}$. Since $e_i\in B_i\subseteq A\cap B$, we have $P\subseteq A+B$.
Let $0\leqslant i,j\leqslant d$ and $b\in B_i$. Then
$$2b=2e_i,\qquad 2e_j-b=b+2e_j-2e_i\in e_i+H.$$
If $i\neq j$, then $2e_j-2e_i\notin H_i$. Indeed, for $i=0$ the sum of the coordinates of $2e_j$ is $2$, and for $i\geqslant1$ the $i$th coordinate of $2e_j-2e_i$ is $2$.
Since $A\cap(e_i+H)=B_i$, we have
$$A\cap(2e_j-B)=B_j,\qquad 2e_j-b=b\quad (b\in B_j).$$
Thus $P\cap(A\mathbin{\widehat{+}}B)=\emptyset$.

Let $z\in H\setminus P$. Take $i$ with $z_i=2$. Then
$$z-2e_i\in H_i\setminus\{0\}.$$
For any $b\in B_i$, we have
$$z-b=b+(z-2e_i)\in B_i\setminus\{b\}.$$
Hence $H\setminus P\subseteq A\mathbin{\widehat{+}}B$.

Let $z\in G\setminus H$. If at least two coordinates of $z$ are odd, put $i=0$.
If $z_j$ is the only odd coordinate of $z$, take $i\in\{1,\ldots,d\}\setminus\{j\}$.
In either case, $z-e_i$ has at least two odd coordinates. Thus
$$z-B_i\subseteq z-e_i+H\subseteq A\setminus B.$$
Hence $G\setminus H\subseteq A\mathbin{\widehat{+}}B$. Therefore
$$A+B=G,\qquad A\mathbin{\widehat{+}}B=G\setminus P.$$
Since $|P|=d+1$, we have $|A\mathbin{\widehat{+}}B|=|G|-d-1$.
For $0\leqslant j\leqslant d$,
$$\nu(2e_j)=|B_j|=2^{d-1}.$$
For each $z\in G\setminus P$, we have $z-B_i\subseteq A$ for some $0\leqslant i\leqslant d$. Thus
$$\nu(z)\geqslant |z-B_i|=2^{d-1}.$$
Hence $\mu(A,B)=2^{d-1}$.
\end{proof}

\begin{proof}[Proof of Corollary \ref{cor:chowla}]
Since $2^{\wedge}(A-a_0)=2^{\wedge}A-2a_0$, we may assume that $a_0=0$.
Let $m$ be odd. If $2^{\wedge}A=A+A$, then by Chowla's theorem \cite{Chowla},
$$|2^{\wedge}A|=|A+A|\geqslant\min\{m,2k-1\}.$$
If $2^{\wedge}A\neq A+A$, then, since $\mathbb Z_m[2]=\{0\}$, by Corollary \ref{cor:lev},
$$|2^{\wedge}A|\geqslant2k-3.$$

Let $m$ be even. Put $U=A\setminus\{0\}$ and take $u\in U$. Since
$$U\subseteq1+2\mathbb Z_m,\qquad u+(U\setminus\{u\})\subseteq2\mathbb Z_m,$$
we have
$$U\mathbin{\dot\cup}\big(u+(U\setminus\{u\})\big)\subseteq2^{\wedge}A.$$
Hence $|2^{\wedge}A|\geqslant |U|+|U|-1=2k-3$.
\end{proof}

\section*{Use of artificial intelligence}
OpenAI Codex was used in developing and checking the proofs and in preparing the manuscript.

\end{document}